\documentclass{amsart}

\usepackage[T1]{fontenc}   
\usepackage{amsmath,amsthm,amsfonts,amssymb}
\usepackage{bm}
\usepackage{graphicx}
\usepackage{color}
\usepackage{mathtools}
\usepackage[colorlinks=true,allcolors=blue!80!black]{hyperref}
\usepackage[capitalize]{cleveref}
\usepackage[all]{xy}
\usepackage{tikz}
\usepackage{tikz-cd}
\usepackage{standalone}
\usepackage{doi}

\usetikzlibrary{calc}

\newcommand{\mathsc}[1]{{\normalfont\textsc{#1}}}

\newcommand{\br}{\mathsc{Braid}}
\newcommand{\braid}{\mathsc{Braid}}
\newcommand{\pbraid}{\mathsc{PBraid}}
\newcommand{\sym}{\mathsc{Sym}}
\newcommand{\conv}{\mathsc{Conv}}

\newcommand{\bs}{\mathbf{s}}
\newcommand{\bt}{\mathbf{t}}
\newcommand{\bx}{\mathbf{x}}
\newcommand{\bc}{\mathbf{c}}

\DeclareBoldMathCommand\bdelta{\delta}

\DeclareMathOperator{\Stab}{Stab}
\DeclareMathOperator{\Hur}{H}

\DeclareMathOperator{\red}{Red}

\theoremstyle{plain}
\newtheorem{thm}{Theorem}[section]
\newtheorem{lem}[thm]{Lemma}
\newtheorem{cor}[thm]{Corollary}
\newtheorem{prop}[thm]{Proposition}
\newtheorem{conj}{Conjecture}
\newtheorem*{thm*}{Theorem}

\newtheorem{mainthm}{Theorem}

\theoremstyle{definition}
\newtheorem{defn}[thm]{Definition}
\newtheorem{rem}[thm]{Remark}

\newtheorem{example}[thm]{Example}

\tikzstyle{BlueLine}=[line width=0.3mm,color=blue,text=black]
\tikzstyle{BluePoly}=[BlueLine,fill=blue!20]
\tikzstyle{RedLine}=[line width=0.3mm,color=red,text=black]
\tikzstyle{RedPoly}=[RedLine,fill=red!20]
\tikzstyle{GreenLine}=[thick,color=green!50!black,text=black]
\tikzstyle{GreenPoly}=[thick,color=green!50!black,fill=green!30,join=bevel]
\tikzstyle{dot}=[shape=circle,draw,color=black,fill=black,inner sep=1.5pt]

\begin{document}

\title{The geometry of the pure Hurwitz action}
\author[Boyd, Dougherty, McCammond, Morris-Wright, Postel-Vinay, Soergel]{Rachael Boyd}
\author[]{Michael Dougherty} 
\author[]{Jon McCammond}
\author[]{Rose Morris-Wright}
\author[]{Chlo\'e Postel-Vinay}
\author[]{Mireille Soergel}
\date{\today}

\begin{abstract}
    The Hurwitz action of the braid group on $n$-tuples of group elements
    has been studied since the 1890s, and while much is known about 
    its orbits, the stabilizers are much more 
    difficult to understand. In this article we study the 
    restricted action by pure braids, providing formulas
    for the Hurwitz action by twists and swings, and 
    articulating the geometric effect on the CAT(0) cube complexes
    associated to right-angled Coxeter groups. We also survey
    the connections between these stabilizers and the
    study of dual Artin groups.
\end{abstract}

\maketitle

\section*{Introduction}

\begin{figure}
  \includegraphics[scale=1]{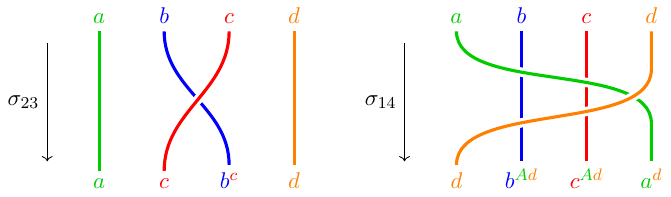}
  \caption{Let $G$ be a group with elements $a,b,c,d$. 
  The standard generator $\sigma_{23} = \sigma_2 \in \braid_4$ (left) sends
  the $4$-tuple $(a\ b\ c\ d)$ to $(a\ c\ b^{c}\ d)$, and 
  the band generator $\sigma_{14} = (\sigma_1 \sigma_2) \sigma_3 (\sigma_1 \sigma_2)^{-1}$
  (right) sends the $4$-tuple $(a\ b\ c\ d)$ to $(d\ b^{Ad}\ c^{Ad}\ a^{d})$.\label{fig:sigma}}
\end{figure}

The formal study of braids began implicitly with an 1891 article
by Adolf Hurwitz, who was examining monodromy permutations for branched
covers of the Riemann sphere \cite{hurwitz1891}. 
Later on, Emil Artin provided a presentation for the $n$-strand braid group
$\braid_n$ using the generators $\sigma_1,\ldots,\sigma_{n-1}$, each of
which can be represented by a braid diagram where two adjacent strands 
are exchanged in a half-twist \cite{artin25}.
Today, Hurwitz's use of $\braid_n$ is referred to as the 
\emph{Hurwitz action}: for any group $G$, the $n$-strand braid
group acts on the $n$-fold product $G^n$ according to the formula
\[
    \sigma_i \cdot (g_1,\ldots,g_n) = 
    (g_1,\ldots, g_{i-1}, g_{i+1}, g_{i+1}^{-1}g_ig_{i+1}, g_{i+2}, \ldots, g_n).
\]
See Figure~\ref{fig:sigma} for an illustration.
One particularly interesting setting arises when $G$ is a Coxeter group,
in which case the orbit and stabilizer of the Hurwitz action have received
plenty of attention over the past century. In this work, we will discuss
the stabilizers of this action, why they are difficult to analyze, 
and how they are related to an important open question in the study of 
Artin groups. To start, we describe the case that inspired Hurwitz,
where $G$ is the symmetric group.

The Hurwitz action appears naturally in the monodromy of complex polynomials.
For example, if $p$ is a degree-$n$ polynomial with $n-1$ distinct real 
critical values $w_1 < w_2 < \cdots < w_{n-1}$, 
then each critical value $w_i$ can be assigned a transposition $s_i$
in the symmetric group $\sym_n$ such that their product 
is the $n$-cycle $s_1 s_2\cdots s_{n-1} = c = (1\ 2\ \cdots\ n)$. 
If two adjacent critical values $w_i$ and $w_{i+1}$ are swapped via a 
rotation about their midpoint, then the monodromy
transpositions are updated via a Hurwitz move (or its inverse, depending on
orientation convention) of $\sigma_i \in \braid_{n-1}$ on $(\sym_n)^{n-1}$.
For more information on this use of monodromy permutations, see 
\cite{lando-zvonkin04} or \cite{dm26}.

Note that the Hurwitz action preserves the product of the entries,
so if $T$ is the set of all transpositions in $\sym_n$, then the action of 
$\braid_{n-1}$ on $(\sym_n)^{n-1}$ restricts to an action
on the subset 
\[
    \red_T(c) = \{(t_1,\ldots,t_{n-1}) \in T^{n-1} \mid t_1\cdots t_{n-1} = c\},
\]
the reduced factorizations of $c$ into elements of $T$.
By the original work of Hurwitz, this restricted action is transitive
\cite{hurwitz1891}; it was later shown that the orbit has size $n^{n-2}$,
as each factorization of $c$ into transpositions corresponds to a unique
tree with $n$ labeled vertices \cite{denes59}. As for the stabilizers of the Hurwitz action,
they are easier to express with a more symmetric generating set of $\braid_n$.

For each $i < j$, define 
$\sigma_{ij} = (\sigma_i\sigma_{i+1}\cdots\sigma_{j-2})
\sigma_{j-1} 
(\sigma_{j-2}^{-1} \cdots \sigma_{i+1}^{-1} \sigma_i^{-1})$. 
Diagrammatically, 
$\sigma_{ij}$ can be viewed as a half-twist between the $i$ and $j$ strands.
These $\binom{n}{2}$ braids are known as the \emph{Birman--Ko--Lee generators}
(or \emph{band generators}),
which were utilized in new solutions for the word and conjugacy problems for 
$\braid_n$ \cite{Birman_Ko_Lee_1998}. Returning to the Hurwitz action
of $\braid_n$ on $\red_T(c)$, let $\{s_1,\ldots,s_{n-1}\}$ be the standard
generating set for $\sym_n$ (so that $s_1\cdots s_{n-1} = c$) and
define $\bs = (s_1,\ldots,s_{n-1})$; then
the stabilizer $\Stab_{\Hur}(\sym_n,\bs)$ is generated by 
all braids of the form $\sigma_{ij}^{m_{ij}}$, where $m_{ij} = 3$ if 
$j = i+1$ and $m_{ij} = 2$ otherwise. 
This stabilizer was first computed by Catanese and Wajnryb via
the monodromy perspective mentioned above; they showed that
$\Stab_{\Hur}(\sym_n,\bs)$ is the fundamental group for the space of
monic complex polynomials with $n+1$ centered roots
which are ``generic'' in the sense that they have distinct 
critical points and distinct critical values \cite{catanese-wajnryb}.

There is a natural algebraic generalization of the action described above.
Let $\Gamma$ be a finite simplicial graph on the vertex set 
$\{v_1,\ldots,v_n\}$, together with a choice of 
$m_{ij} \in \{2,3,\ldots\} \cup \{\infty\}$ for each $i < j$
such that $m_{ij} = \infty$ if and only if $v_i$ and $v_j$ are not
connected by an edge\footnote{There are two conventions
    for labeling $\Gamma$ in the study of Artin groups: one in which missing edges are labeled by 
    $\infty$, and one in which they are labeled by $2$. 
    In this article, missing edges correspond to missing 
    relations, i.e. $m_{ij} = \infty$.} in $\Gamma$.
We think of finite values of $m_{ij}$ as edge labels in $\Gamma$.
The \emph{Coxeter group} associated to $\Gamma$
is defined by the presentation
\[
    W_\Gamma = \left\langle s_1,\ldots,s_n \Bigm\vert s_i^2 = 1 \text{ and } 
    \underbrace{s_is_js_i\cdots}_{\text{length }m_{ij}} = 
    \underbrace{s_js_is_j\cdots}_{\text{length }m_{ij}} 
    \text{ for all } i \neq j
    \right\rangle,
\]
and the corresponding \emph{Artin group} is
\[
    A_\Gamma = \left\langle x_1,\ldots,x_n \Bigm\vert 
    \underbrace{x_ix_jx_i\cdots}_{\text{length }m_{ij}} = 
    \underbrace{x_jx_ix_j\cdots}_{\text{length }m_{ij}} 
    \text{ for all } i \neq j
    \right\rangle.
\]
As an example, the symmetric group $\sym_n$ is a 
Coxeter group with $\braid_n$ as its corresponding Artin 
group\footnote{Note that while Artin groups can be viewed
as a generalization of braid groups, the ``Hurwitz action'' 
always refers to an action by the braid group.
}.
Given a Coxeter group $W_\Gamma$, let $T$ be the 
set of all conjugates of the standard generators $s_1,\ldots,s_n$;
then a \emph{Coxeter element} $c\in W_\Gamma$ is defined to be the 
product of the standard generators in any order, and $\red_T(c)$ is the
set of reduced factorizations of $c$ with respect to $T$.
As before, the $n$-strand braid group acts by Hurwitz moves
on $\red_T(c)$, so it is natural to ask: for each factorization
$\bc = (t_1,\ldots,t_n) \in \red_T(c)$, what can one say about the
orbit and stabilizer of $\bc$ under the Hurwitz action?

As it turns out, the Hurwitz action of $\braid_n$ on
$\red_T(c)$ is transitive for any choice of Coxeter element
$c$ in any Coxeter group $W_\Gamma$. As mentioned above, this
was proven for $\sym_n$ by Hurwitz, \cite{hurwitz1891},
then extended to finite Coxeter groups by Deligne in an
unpublished 1974 letter to Looijenga \cite{deligne-letter}. 
A published proof for the finite case was later given by Bessis 
\cite{bessis03}. In 2010, a uniform proof for all Coxeter groups 
was given by Igusa and Schiffler \cite{igusa-schiffler10}.
So, for any factorization $\bc$ of a Coxeter element $c \in W_\Gamma$,
the orbit of $\bc$ under the Hurwitz action is precisely $\red_T(c)$.
See also the work of Baumeister, Dyer, Stump, and Wegener for a 
brief proof of this result, together with a generalization to parabolic
Coxeter elements \cite{baumeister14}.

Much less is known about the stabilizer for the Hurwitz action 
on reflection factorizations of Coxeter elements, although there
is a natural candidate for its generators. 
Let $W_\Gamma$ be a Coxeter group with standard generating set
$S = \{s_1,\ldots,s_n\}$ and define the canonical factorization
$\bs = (s_1,\ldots,s_n)$ for the Coxeter element $c = s_1\cdots s_n$. 
Also, define $\mathcal{T}_\Gamma = \{\sigma_{ij}^{m_{ij}} \mid m_{ij} <\infty\}$
and observe that this is a finite set of powers of Birman--Ko--Lee 
generators for the $n$-strand braid group. 
In an unpublished manuscript from 1991, Kluitmann posed the following conjecture \cite{kluitmann91}.

\begin{conj}
    \label{conj:hurwitz-stab-basic}
    The Hurwitz stabilizer $\Stab_{\Hur}(W_\Gamma,\bs)$
    is the subgroup of $\braid_n$ generated by $\mathcal{T}_\Gamma$.
\end{conj}

It is straightforward to show that Conjecture~\ref{conj:hurwitz-stab-basic} 
is equivalent to the following more general version.

\begin{conj}
    \label{conj:hurwitz-stab-general}
    Let $\bc \in \red_T(c)$ and fix $\beta \in \braid_n$ with
    $\bc = \beta \cdot \bs$. Then the Hurwitz stabilizer $\Stab_{\Hur}(W_\Gamma,\bc)$
    is the subgroup of $\braid_n$ generated by $\beta\mathcal{T}_\Gamma\beta^{-1}$.
\end{conj}

The conjectures above have been proven only in select cases, beginning
with type $A_n$ (where $W_\Gamma = \sym_{n+1}$) in work of
Catanese--Wajrnryb as mentioned above. This result was later
generalized by D{\"o}rner to prove the conjectures 
for the other simply laced finite Coxeter groups
(also known as type ADE, in which $m_{ij} \in \{2,3\}$) \cite{dorner93}. 
The conjectures have also been proven
when $W_\Gamma$ is of large type (i.e. $m_{ij} \geq 3$)
in Kluitmann's unpublished manuscript \cite{kluitmann91} and 
in recent work of O'Brien \cite{obrien26}. 

The next natural setting to consider is when $m_{ij} \in \{2,\infty\}$,
in which case $W_\Gamma$ and $A_\Gamma$ are said to be
\emph{right-angled}. These are among the best-understood 
classes of Coxeter groups and Artin groups---they have
solvable word problems and are known to act geometrically
on CAT(0) cube complexes, for example---yet very little is
known about their Hurwitz stabilizers. To give a concrete
example, let $\Gamma$ be a 5-cycle graph in which each edge
is labeled by a $2$. Then the corresponding
Coxeter group is given by the presentation
\[
    W_\Gamma = \langle s_1,s_2,s_3,s_4,s_5 \mid 
    (s_1s_2)^2 = 
    (s_2s_3)^2 = 
    (s_3s_4)^2 = 
    (s_4s_5)^2 = 
    (s_5s_1)^2 = 1    
    \rangle
\]
and may be geometrically interpreted as the group generated by
reflections through the sides of a hyperbolic right-angled pentagon.
In particular, this means that $W_\Gamma$ is a Gromov-hyperbolic group. 
Even in this relatively tame setting, 
Conjecture~\ref{conj:hurwitz-stab-basic} remains open.

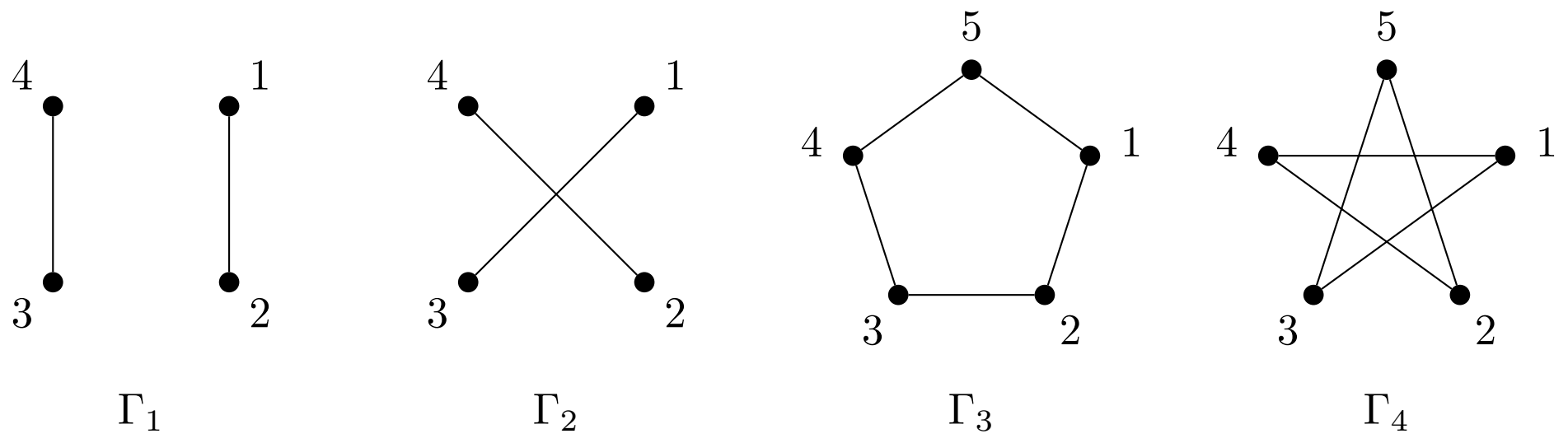
\begin{figure}
    \centering
    \begin{tikzpicture}
        \tikzstyle{dot}=[shape=circle,draw,color=black,fill=black,inner sep=1.5pt]
        \begin{scope}[shift={(-5,0)}]
            \foreach \i in {1,2,3,4} {
                \node[dot] (a\i) at (135-90*\i:1cm) {};
                \node () at (135-90*\i:1.35cm) {$\i$};
            }
            \draw (a1) -- (a2);
            \draw (a3) -- (a4);
            \node () at (270:1.75cm) {$\Gamma_1$};
        \end{scope}

        \begin{scope}[shift={(-5/3,0)}]
            \foreach \i in {1,2,3,4} {
                \node[dot] (a\i) at (135-90*\i:1cm) {};
                \node () at (135-90*\i:1.35cm) {$\i$};
            }
            \draw (a1) -- (a3);
            \draw (a2) -- (a4);
            \node () at (270:1.75cm) {$\Gamma_2$};
        \end{scope}

        \begin{scope}[shift={(5/3,0)}]
            \foreach \i in {1,2,3,4,5} {
                \node[dot] (a\i) at (90-72*\i:1cm) {};
                \node () at (90-72*\i:1.35cm) {$\i$};
            }
            \draw (a1) -- (a2) -- (a3) -- (a4) -- (a5) -- (a1);
            \node () at (270:1.75cm) {$\Gamma_3$};
        \end{scope}

        \begin{scope}[shift={(5,0)}]
            \foreach \i in {1,2,3,4,5} {
                \node[dot] (a\i) at (90-72*\i:1cm) {};
                \node () at (90-72*\i:1.35cm) {$\i$};
            }
            \draw (a1) -- (a3) -- (a5) -- (a2) -- (a4) -- (a1);
            \node () at (270:1.75cm) {$\Gamma_4$};
        \end{scope}
    \end{tikzpicture}
    \caption{Although $\Gamma_1$ and $\Gamma_2$ determine isomorphic Coxeter groups, the two different orderings on the vertices 
    produce distinct canonical Coxeter elements.
    Similarly, the Coxeter groups associated to $\Gamma_3$ and 
    $\Gamma_4$ are isomorphic, but the different vertex orderings 
    lead to distinct Coxeter elements.
    }
    \label{fig:four-graphs}
\end{figure}

It is important to note that in both conjectures above, one must choose
a linear ordering of $S$ in order to construct the canonical factorization
$\bs$, and different choices may lead to different Hurwitz stabilizers.
For example, let $\Gamma_1$ be the graph on vertex set $\{v_1,v_2,v_3,v_4\}$
with edges $\{v_1,v_2\}$ and $\{v_3,v_4\}$, each labeled by $m_{12} = 2 = m_{34}$
(see Figure~\ref{fig:four-graphs}).
Then $W_{\Gamma_1}$ is isomorphic to the free product $\mathbb{Z}^2 \ast \mathbb{Z}^2$,
and if we choose $\bs = (s_1,s_2,s_3,s_4)$, it is not hard to show that 
the Hurwitz stabilizer $\Stab_{\Hur}(W_{\Gamma_1},\bs)$ is isomorphic
to $\mathbb{Z}^2$. On the other hand, if $\Gamma_2$ has the same vertex set,
but with edges $\{v_1,v_3\}$ and $\{v_2,v_4\}$, then $W_{\Gamma_2}$ is still
isomorphic to $\mathbb{Z}^2 \ast \mathbb{Z}^2$, but $\Stab_{\Hur}(W_{\Gamma_2},\bs)$
is conjectured to be isomorphic to the free group $\mathbb{F}_2$; even in
this small case, the conjecture remains open.

More generally, if $W_\Gamma$ is a right-angled Coxeter group
with standard ordered generating set $\bs = (s_1,\ldots,s_n)$, then
Conjecture~\ref{conj:hurwitz-stab-basic} asserts that the Hurwitz
stabilizer $\Stab_{\Hur}(W_\Gamma,\bs)$ is generated by braids of the
form $\sigma_{ij}^2$, also referred to as \emph{twists} $T_{ij}$.
While it is straightforward to show that 
$\Stab_{\Hur}(W_\Gamma,\bs) \leq \pbraid_n$ 
(Lemma~\ref{lem:pure-marked-group-stabilizer}), 
it is surprisingly difficult to work with subgroups of the pure
braid group generated by twists, as illustrated in 
Examples~\ref{ex:forbidden-conjugate} and \ref{ex:forbidden-commutator}.

\begin{figure}
    \includegraphics{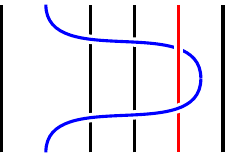}
    \caption{The twist $T_{25}$ in $\pbraid_6$}
    \label{fig:twist-example}
\end{figure}

The pure braid group $\pbraid_n$ can be viewed as the mapping class group
of the $n$-punctured unit disk which fixes the punctures pointwise.
Arranging the punctures in a circle with labels increasing clockwise,
each $T_{ij}$ is a Dehn twist around a simple closed curve which encloses
the punctures labeled $i$ and $j$ and, aside from a small neighborhood
around each of those two punctures, does not travel outside the convex
hull of all $n$ punctures. See Figure~\ref{fig:twist-example} for a 
diagrammatic example. One can similarly define the swing $S_A$ to
for each $A \subseteq \{1,\ldots,n\}$ to be a Dehn twist about a curve
enclosing the punctures labeled by elements in $A$; see 
Figure~\ref{fig:swing-arcs}. Note that $T_{ij} = S_{\{ij\}}$. 
The set of $\binom{n}{2}$ twists $T_{ij}$
forms Artin's original generating set for $\pbraid_n$ \cite{artin47},
and the set of all swings forms a generating set articulated by
Margalit and the third author
\cite{Margalit_McCammond_2009}. Our first main theorem provides
formulas for the Hurwitz action under each of these generators.
For the sake of convenience, we write $A$ for the inverse $a^{-1}$,
$a^b$ for the conjugate $Bab$, and $[a,b]$ for the commutator
$ABab$.

\begin{mainthm}[Theorem~\ref{thm:twist-swing-formulas}]
    \label{mainthm:twist-swing-formulas}
    Let $A = \{a_1,\ldots,a_k\}$ with $1 \leq a_1 < \cdots < a_k \leq n$.
    Then the swing $S_A$ acts on $G^n$ by the formula 
    $S_A \cdot (g_1,\ldots,g_n) = (g_1^{h_1},\ldots,g_n^{h_n})$,
    where
    \[
        h_m = \begin{cases}
            g_{a_1} g_{a_2} \cdots g_{a_k} & \text{if } m \in A \\
            [g_{a_1} \cdots g_{a_i}, g_{a_{i+1}}\cdots g_{a_k}] & \text{if } 
            a_i < m < a_{i+1} \\
            1 & \text{if } m < a_1 \text{ or } a_k < m.
        \end{cases}
    \]
    In particular, 
    \[
        T_{ij} \cdot (g_1,\ldots,g_n) = 
        (g_1,\ldots,g_{i-1},g_i^{g_ig_j}, g_{i+1}^{[g_i,g_j]},\ldots,
        g_{j-1}^{[g_i,g_j]}, g_j^{g_ig_j}, g_{j+1},\ldots,g_n).
    \]
\end{mainthm}

 Considering that \Cref{conj:hurwitz-stab-basic} states that for a right angled Coxeter group $W_\Gamma$ the Hurwitz stabilizer $\Stab_{\Hur}(W_\Gamma,\bc)$ is generated by twists, the above theorem provides a key tool for understanding how these conjectured generators act on $W_\Gamma^n$. However, the complex nature of subgroups of $\pbraid_n$ generated by twists, as illustrated in the examples in \Cref{sec:pure-braids-twist-subgroups}, means that we need a more intuitive way to understand these twists. Fortunately, right-angled Coxeter groups act on CAT(0) cube complexes, and we can use this geometry to gain a better understanding of elements of $\Stab_{\Hur}(W_\Gamma,\bc)$.

Any right-angled Coxeter group $W_\Gamma$ acts by reflections on a CAT(0) cube complex, $\Sigma_\Gamma$ called the Davis complex. Each conjugate of a generator can be associated to a hyperplane in $\Sigma_\Gamma$ and so we can associate a given factorization of the Coxeter element $\bc$ to an $n$-tuple of hyperplanes $(h_1,\dots, h_n)$ in $\Sigma_\Gamma$ and extend the Hurwitz action to a map on these $n$-tuples of hyperplanes.  An element $\sigma\in \pbraid_n$ will be in $\Stab_{\Hur}(W_\Gamma,\bc)$ if and only if this map stabilizes $h_i$ for all $i$.  This motivates a study of this geometry and the induced maps on  $n$-tuples of hyperplanes.  
\Cref{lem:twists acting on hyperplanes} describes how a given twist element $T_{ij}$ permutes a given $n$-tuple of hyperplanes.
\begin{mainthm}[\Cref{lem:twists acting on hyperplanes}]
    \label{mainthm:twist-action-hyperplanes}
Given an $n$-tuple of hyperplanes $(h_1,\dots, h_n)$ in $\Sigma_\Gamma$ corresponding to a Coxeter element $\bc\in \red_T(c)$, the Hurwitz action of $T_{ij}$ on $(h_1,\dots, h_n)$ determines a new $n$-tuple of hyperplanes $(\tau(h_1),\dots, \tau (h_n))$ as follows: 
\begin{enumerate}
    \item If $h_i$ and $h_j$ intersect then $h_k=\tau(h_k)$ for all $1\leq k\leq n$.
    \item If $h_i$ and $h_j$ are parallel then, up to a change in basepoint, $\tau(h_i)=h_i$ $\tau(h_j)=h_j$, and for all other indices $\tau(h_k)$ is a translation of $h_k$ by $2d$ where $d$ is the distance between $h_i$ and $h_j$. The direction of translation depends on the value of $k$.
\end{enumerate}
\end{mainthm}

We can use the CAT(0) geometry of $\Sigma_\Gamma$ to gain more intuition about why particular products of twists are or are not contained in $\Stab_{\Hur}(W_\Gamma,\bs)$ (See \Cref{sec:geometry} for examples). However, generalizing this to arbitrary products of twists in order to prove \Cref{conj:hurwitz-stab-basic} in the right-angled case has been more difficult and remains open.

While much of the work on Hurwitz actions began in algebraic geometry,
our interest comes from applications to Artin groups. In contrast to
Coxeter groups, which are relatively well-understood, Artin groups
have remained somewhat mysterious aside from a handful of cases.
For example, Tits gave a uniform solution to the word problem for Coxeter groups in the 1960s \cite{tits69}; the word problem for Artin groups remains open, although a recent claim has been made by OpenAI \cite{openai-parabolics}. Even still,
Coxeter groups were shown to be linear by Tits in 1961 
(though unpublished for some time---see e.g.~\cite{tits_collection}) and shown to be CAT(0) by Moussong in 1988 \cite{moussong88},
yet neither property has yet been resolved for Artin groups.

One promising approach to understanding Artin groups
came from the aforementioned Birman--Ko--Lee generators for the
braid group. Shortly after their work, Brady \cite{Brady_2001},
Brady--Watt \cite{brady-watt02}, and Bessis \cite{bessis03} 
generalized the Birman--Ko--Lee construction to obtain
what is now known as the \emph{dual presentation} for 
spherical Artin groups. This was further generalized
in work of John Crisp and the third author (see e.g.~\cite{mccammond15}):
for each Coxeter group $W_\Gamma$ and Coxeter element $c$, 
there is an associated \emph{dual Artin group} $A_{\Gamma,c}^\ast$
with a canonical surjective homomorphism $A_\Gamma \to 
A_{\Gamma,c}^\ast$. We refer to the following as the
\emph{dual Artin isomorphism conjecture}.

\begin{conj}
    \label{conj:dual-artin-isom}
    Given a Coxeter element $c$ in $W_\Gamma$, the canonical map 
    $A_\Gamma \to A_{\Gamma,c}^\ast$ is an isomorphism.
\end{conj}

Part of the appeal for this conjecture comes from the powerful
combinatorial structure of dual Artin groups. 
For example, the isomorphism between Euclidean Artin groups
and their dual counterparts was an essential tool in 
the resolution of the word problem by McCammond--Sulway \cite{mccammond17} 
and the proof of the $K(\pi,1)$ conjecture by Paolini--Salvetti 
\cite{paolini21} in this case. To date, Conjecture~\ref{conj:dual-artin-isom} 
has been verified in the following cases.

\begin{thm*}
    The canonical map $A_\Gamma \to A_{\Gamma,c}^*$ is an 
    isomorphism when $A_\Gamma$ belongs to one of the following
    classes of Artin groups:
    \begin{itemize}
    	\item spherical Artin groups \cite{brady-watt02,bessis03,chapuy22};
        \item free groups \cite{bessis06};
    	\item Euclidean Artin groups \cite{mccammond17,paolini21};
    	\item 3-generator Artin groups \cite{delucchi24};
        \item XL Artin groups, in which $m_{ij} \geq 4$ for all $i \neq j$
        \cite{obrien26}.
    \end{itemize}
    None of the above results depend on the choice of Coxeter element $c$.
\end{thm*}

In addition, Resteghini has proven the conjecture for free and direct 
products of Artin groups where the conjecture is already known to hold, 
subject to some requirements on the Coxeter element \cite{resteghini24}.
There are no known counterexamples to Conjecture~\ref{conj:dual-artin-isom}.
Notably, the conjecture
remains open for right-angled Artin groups. 

In particular, if $\Gamma_1$ and $\Gamma_2$ are the example graphs mentioned in \Cref{fig:four-graphs}, then Conjecture~\ref{conj:dual-artin-isom} 
can be proven for $W_{\Gamma_1}$ with the depicted vertex ordering, but the 
conjecture is open for $W_{\Gamma_2}$. If $\Gamma_3$ and $\Gamma_4$ are as depicted
in Figure~\ref{fig:four-graphs}, then the conjecture is open in both cases; it is
not even known whether the two dual Artin groups $A_{\Gamma_3,c}^\ast$ and $A_{\Gamma_4,c}^\ast$ are isomorphic to one another,
let alone to their standard counterparts.

In order to prove the dual Artin isomorphism conjecture, we must 
develop a better understanding of the Hurwitz action, as well as a 
second, related action of the braid group. The \emph{Artin action} 
of $\braid_n$ on the free group 
$\mathbb{F}_n = \langle x_1,\ldots,x_n \rangle$ is given by the formula
\[
    x_j \star \sigma_i = \begin{cases}
        x_{i+1} & \text{if } j=i \\
        x_i^{x_{i+1}} & \text{if } j = i+1 \\
        x_j & \text{otherwise}
    \end{cases}
\]
and for all $\beta \in \braid_n$, we have
$\beta \cdot (x_1,\ldots,x_n) = (x_1\star \beta,\ldots,x_n \star \beta)$.
Put another way, let $\Phi_\beta$ be the automorphism of $\mathbb{F}_n^n$ 
determined by the (left) Hurwitz action of $\beta$,
let $\phi_\beta$ be the automorphism of $\mathbb{F}_n$ determined
by the (right) Artin action of $\beta$, and let 
$p_i\colon \mathbb{F}_n^n \to \mathbb{F}_n$ be the projection map onto
the $i$th coordinate; then $p_i \circ \Phi_\beta = \phi_\beta \circ p_i$.

Let $\pi_W \colon \mathbb{F}_n \to W_\Gamma$ and
$\pi_A \colon \mathbb{F}_n \to A_\Gamma$ be the canonical maps
which send the generators $x_1,\ldots,x_n$ of $\mathbb{F}_n$ to
the generators of $W_\Gamma$ and $A_\Gamma$ respectively, and
let $\Pi_W \colon \mathbb{F}_n^n \to W_\Gamma^n$ and
$\Pi_A \colon \mathbb{F}_n^n \to A_\Gamma^n$ be the natural
generalizations by applying $\pi_W$ and $\pi_A$ to each entry.
The following theorem collects two statements which appeared
in recent work of Resteghini and O'Brien, each of which is
equivalent to the dual Artin isomorphism conjecture.

\begin{thm*}[\cite{resteghini24,obrien26}]
    \label{mainthm:dual-isom-tfae}
    Let $W_\Gamma$ be a Coxeter group, let $c\in W_\Gamma$ be
    the canonical Coxeter element, and let $\bx = (x_1,\ldots,x_n)$ in 
    $\mathbb{F}_n^n$. The following are equivalent:
    \begin{enumerate}
        \item The canonical map $A_\Gamma \to A_{\Gamma,c}^\ast$ is
        an isomorphism;
        \item For all $\beta \in \braid_n$, 
        $\beta \cdot \Pi_W(\bx) = \Pi_W(\bx)$ 
        if and only if $\beta \cdot \Pi_A(\bx) = \Pi_A(\bx)$;
        \item For all $\beta \in \braid_n$, 
        $\pi_W(x_i) = \pi_W(x_i) \star \beta$ 
        if and only if $\pi_A(x_i) = \pi_A(x_i) \star \beta$.
    \end{enumerate}
\end{thm*}

It is in this sense that the dual Artin isomorphism conjecture
is directly connected to the behavior of the Hurwitz action (and
Artin action) of the braid group on reflection factorizations of
a Coxeter element.

The article is structured as follows.
In Section~\ref{sec:pure-braids-twist-subgroups} we recall some 
basic properties of pure braid groups and the subgroups generated
by twists which appear in Conjecture~\ref{conj:hurwitz-stab-basic}.
Section~\ref{sec:pure-hurwitz-action} concerns the Hurwitz action
of the pure braid group and includes our formulas for the actions of 
twists and swings, Section~\ref{sec:hurwitz-stabilizers} describes
what we know about the stabilizers of these actions, 
and in Section~\ref{sec:geometry} these ideas 
are applied to the geometry of the cube complexes associated to right-angled
Artin groups, including the proof of Theorem~\ref{mainthm:twist-action-hyperplanes}.
Finally, we articulate the consequences for dual Artin groups in
Section~\ref{sec:DualArtin}.

\subsection*{Acknowledgments}
We are grateful to the American Institute of 
Mathematics (AIM) for supporting this
project through the AIM SQuaRE program, as 
well as to Ruth Charney, Kasia Jankiewicz, and 
Kevin Schreve for their organization of the
2023 AIM workshop ``Geometry and Topology of Artin 
Groups,'' where this project began. We also
thank Daniel Halmrast, Jingyin Huang, Michael L{\"o}nne, 
Sean O'Brien, Luis Paris, Sirio Resteghini, and Mario 
Salvetti for helpful conversations.
RB was partially supported by a Leverhulme Trust
Research Project Grant (RPG-2025-092).
MD was partially supported by NSF grant DMS-2532608. 
JM was partially supported by NSF grant DMS-2204001.

\subsection*{AI statement}
AI tools were not used in developing the mathematical 
content or exposition of this article.
An AI tool (ChatGPT 3.5) was used to assist in creating 
Figure~\ref{fig: pentatgon_hyperplanes}.

\section{Pure braids and twist subgroups}
\label{sec:pure-braids-twist-subgroups}

In this section, we introduce some background for the pure braid group
and its action by Hurwitz moves. We begin by providing more formal 
definitions for a few of the objects mentioned in the introduction.

\begin{defn}
    \label{def:braid-group}
    The \emph{$n$-strand braid group} is the Artin group given by the presentation
    \[
        \br_n = \left\langle 
            \sigma_1,\ldots,\sigma_{n-1} \mid
            \begin{array}{cr}
                \sigma_i \sigma_j = \sigma_j \sigma_i & \text{if } |i-j| > 1 \\
                \sigma_i \sigma_j \sigma_i = \sigma_j \sigma_i \sigma_j &
                \text{if } |i-j| = 1
            \end{array}
        \right\rangle.
    \]
    The corresponding Coxeter group is the symmetric group $\sym_n$,
    and the kernel of the natural surjective homomorphism $\br_n \to \sym_n$
    is the \emph{pure braid group} $\pbraid_n$. 
\end{defn}

Topologically, both the braid group and the pure braid group can
be viewed as mapping class groups.

\begin{defn}
    \label{def:pure-braid-group}
    Let $\mathbf{D}_n$ denote the closed unit disk with $n$ punctures,
    arranged in a circle and numbered $1$ through $n$ clockwise. 
    Then the mapping class group of $\mathbf{D}_n$ is
    isomorphic to $\br_n$, and the subgroup of mapping classes which preserve
    the punctures pointwise is isomorphic to the pure braid group $\pbraid_n$.
    Equivalently, one may view $\br_n$ as the fundamental group for the
    unordered configuration space of $n$ points in a closed disk, whereas $\pbraid_n$
    is the fundamental group for the \emph{ordered} configuration space. 
\end{defn}

The first presentation of the pure braid group $\pbraid_n$ is due to Artin
\cite{artin47} and uses $\binom{n}{2}$ generators, each of which corresponds
to a Dehn twist $T_{ij}$ around a simple loop which encloses the punctures labeled
$i$ and $j$, and no others. In terms of the usual presentation for the braid group,
$T_{ij} = \sigma_i\sigma_{i+1}\cdots\sigma_{j-2}
\sigma_{j-1}^2 \sigma_{j-2}^{-1} \cdots \sigma_{i+1}^{-1} \sigma_i^{-1}$.
In terms of the Birman--Ko--Lee generators, $T_{ij} = \sigma_{ij}^2$.

Since the pure braid group consists of mapping classes which preserve
the punctures pointwise, one can forget some number of punctures to
obtain a well defined map from $\pbraid_n$ to a pure braid group on
a smaller number of strands.

\begin{defn}
    \label{def:birman-exact-sequence}
    Let $r_n \colon \pbraid_n \to \pbraid_{n-1}$ be the map which transforms
    each pure braid by removing the $n$th strand. It is straightforward to
    see that this is a group homomorphism, and it is surjective since any braid
    in $\pbraid_{n-1}$ has a preimage in $\pbraid_n$ which can be obtained
    by inserting an $n$th strand which does not interact with any other strand.
    This map fits into the \emph{Birman exact sequence}
    \[
        \begin{tikzcd}
            \ker r_n
            \arrow[r, hook]
            & \pbraid_n
            \arrow[r, two heads, "r_n"] 
            & \pbraid_{n-1}
        \end{tikzcd}
    \]
    where the kernel of $r_n$ is a free group of rank $n-1$ which is generated by
    the twists $T_{1n}, T_{2n}, \ldots, T_{n-1,n}$. Thus 
    $\pbraid_n$ is the semidirect product $\mathbb{F}_{n-1} \rtimes \pbraid_{n-1}$,
    and by iterating, one obtains $\pbraid_n \cong \mathbb{F}_{n-1} \rtimes 
    \mathbb{F}_{n-2} \rtimes \cdots \rtimes \mathbb{F}_1$. 
\end{defn}

The relations in Artin's presentation of the pure braid group can be 
cumbersome to work with, which motivated the introduction of two new 
generating sets in \cite{Margalit_McCammond_2009}. 
First, we will need some definitions for subsets of $\{1,\ldots,n\}$.

\begin{figure}
    \centering
    \begin{tikzpicture}
        \begin{scope}[shift={(-2.5,0)}]
            \foreach \i in {1,...,10} {
                \coordinate (a\i) at (36-36*\i:1.2cm);
                \node () at (36-36*\i:1.6cm) {$\i$};
            }
            \filldraw[BluePoly] (a3) -- (a5) -- (a10) -- cycle;
            \draw[RedLine] (a4) -- (a9);
            \filldraw[GreenPoly] (a6) -- (a7) -- (a8) -- cycle;
            \foreach \i in {1,...,10} {
                \coordinate[dot] () at (a\i) {};
            }
        \end{scope}

        \begin{scope}[shift={(2.5,0)}]
            \foreach \i in {1,...,10} {
                \coordinate (a\i) at (36-36*\i:1.2cm);
                \node () at (36-36*\i:1.6cm) {$\i$};
            }
            \filldraw[BluePoly] (a3) -- (a5) -- (a2) -- cycle;
            \draw[RedLine] (a1) -- (a9);
            \filldraw[GreenPoly] (a6) -- (a7) -- (a8) -- cycle;
            \foreach \i in {1,...,10} {
                \coordinate[dot] () at (a\i) {};
            }
        \end{scope}
    \end{tikzpicture}
    \caption{On the left, $A = \{3,5,10\}$ and $B = \{6,7,8\}$
    are noncrossing since their convex hulls are disjoint, but 
    $A$ and $C = \{4,9\}$ are crossing. On the right, the triple
    $(A,B,C)$ is admissible, where $A = \{2,3,5\}$, $B = \{6,7,8\}$,
    and $C = \{1,9\}$, but $(B,A,C)$ is not.}
    \label{fig:admissible}
\end{figure}
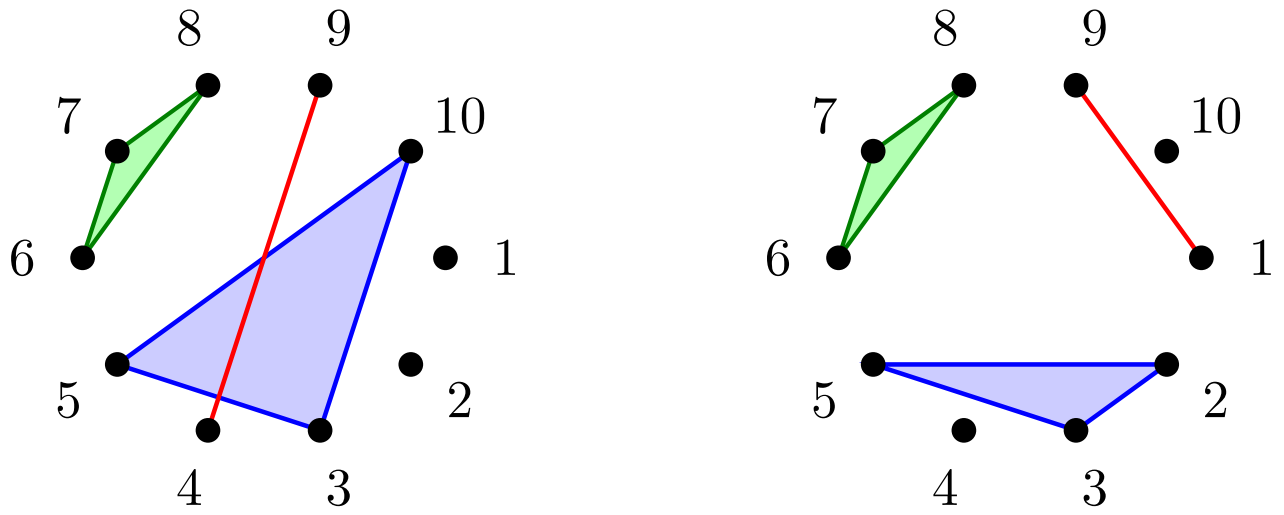

\begin{defn}
    \label{def:noncrossing-admissible}
    Consider a convex $n$-gon in the Euclidean plane,
    with vertices labeled $1,\ldots,n$ clockwise. 
    For each subset $A \subseteq \{1,\ldots,n\}$, let
    $\conv(A)$ denote the convex hull of the vertices
    which are labeled by elements of $A$. Nonempty subsets
    $A$ and $B$ of $\{1,\ldots,n\}$ are then said to be 
    \emph{noncrossing} if $\conv(A)$ and $\conv(B)$ are
    disjoint. Furthermore, let $A$, $B$, and $C$ be
    nonempty subsets of $\{1,\ldots,n\}$ which are pairwise noncrossing;
    we say that the ordered triple $(A,B,C)$ is \emph{admissible} if 
    one can trace along the boundary of $\conv(A \cup B \cup C)$ 
    clockwise to encounter the elements of $A$, $B$, and $C$ in sequence.
    See Figure~\ref{fig:admissible} for an illustration and compare
    with \cite[Definition~1.6]{Margalit_McCammond_2009}.
\end{defn}

In the \emph{twist presentation}, the pure braid group is generated by
``twists'' $T_{A,B}$ where $A$ and $B$ are noncrossing subsets of 
$\{1,\ldots,n\}$. When $A = \{i\}$ and $B = \{j\}$, we simply write 
$T_{ij}$ as above instead of $T_{A,B}$. First, we will make
use of the following result.

\begin{lem}[\protect{\cite[Definition~3.3]{Margalit_McCammond_2009}}]
    \label{lem:twist-decomposition}
    If $A$, $B$, and $C$ are pairwise noncrossing subsets of $\{1,\ldots,n\}$ 
    such that $(A,B,C)$ is admissible, then
    $T_{A,B\sqcup C} = T_{A,C} T_{A,B}$. 
\end{lem}

Note that our order of multiplication differs from the convention 
adopted in \cite{Margalit_McCammond_2009}; we apply twists in a
right-to-left order rather than left-to-right. Iterative application
of Lemma~\ref{lem:twist-decomposition} yields this helpful identity.

\begin{cor}
    \label{cor:point-pushing-decomposition}
    Suppose $1 \leq a_1 < a_2 < \cdots < a_k \leq n$ and let
    $B = \{a_1,a_2,\ldots,a_{k-1}\}$. Then the twist $T_{B,a_k}$
    is equal to the product of twists 
    $T_{a_{k-1} a_k} \cdots T_{a_2 a_k} T_{a_1 a_k}$.
\end{cor}

The \emph{swing presentation} is generated by ``swings'' $S_A$,
each of which is a clockwise Dehn twist around a simple loop enclosing 
the punctures in $A$. For example, $S_{\{1,\ldots,n\}}$ is the 
``full swing'' which generates the infinite cyclic center of
$\braid_n$. While we will not need the full definition for 
this presentation, we will make use of the following relationship 
between swings and twists.

\begin{lem}[\protect{\cite[Lemma~4.8]{Margalit_McCammond_2009}}]
    \label{lem:swing-twist-relation}
    Suppose that $B$ and $C$ are noncrossing subsets of $\{1,\ldots,n\}$ and
    let $A = B \sqcup C$. Then $S_A$ is equal to the product $S_B S_C T_{B,C}$,
    as well as all rearrangements of those three braids. 
\end{lem}

Combining Corollary~\ref{cor:point-pushing-decomposition} with 
Lemma~\ref{lem:swing-twist-relation} produces a useful expression.

\begin{cor}
    \label{cor:swing-as-product-of-twists}
    Suppose $1 \leq a_1 < a_2 < \cdots < a_k \leq n$ and let
    $A = \{a_1,a_2,\ldots,a_k\}$. 
    If we let $B = A - \{a_k\}$, then $S_A = S_B T_{B,a_k}$, and
    consequently the swing $S_A$ is equal to the product
    \[
        (T_{a_1a_2})(T_{a_2a_3}T_{a_1a_3}) \cdots (T_{a_{k-1}a_k} \cdots T_{a_2a_k} T_{a_1a_k})
    \]
    as well as all $\binom{k}{2}$ cyclic shifts of that product.
\end{cor}

For example, if $A = \{1,2,3,4\}$, then we write $S_A = S_{1234}$ and have
\begin{align*}
    S_{1234} 
    &= T_{12} T_{23} T_{13} T_{34} T_{24} T_{14} \\
    &= T_{23} T_{13} T_{34} T_{24} T_{14} T_{12} \\
    &= T_{13} T_{34} T_{24} T_{14} T_{12} T_{23} \\
    &= T_{34} T_{24} T_{14} T_{12} T_{23} T_{13} \\
    &= T_{24} T_{14} T_{12} T_{23} T_{13} T_{34} \\
    &= T_{14} T_{12} T_{23} T_{13} T_{34} T_{24}. 
\end{align*}
We will also benefit from a useful fact about commuting.

\begin{lem}
    \label{lem:commuting-swings}
    Let $A$ and $B$ be subsets of 
    $\{1,\ldots,n\}$ with $|A| > 1$ and $|B| > 1$.
    Then the swings $S_A$ and $S_B$ commute 
    if and only if either $A$ and $B$ are noncrossing or one is contained 
    in the other. 
\end{lem}

\begin{proof}
    The pure braid group can be viewed as the mapping class group
    for an $n$-punctured disk, in which each swing $S_A$ is a 
    Dehn twist around a particular curve enclosing the punctures in $A$.
    Since Dehn twists around two curves commute if and only if the
    curves are disjoint, the claim follows.
\end{proof}

Note in particular that the preceding lemma
implies that $T_{14}T_{23} = T_{23}T_{14}$,
but $T_{13}T_{24} \neq T_{24}T_{13}$. 

For the remainder of this section, we will define and examine the 
subgroups of the pure braid group generated by twists, as 
mentioned in Conjecture~\ref{conj:hurwitz-stab-basic}.

\begin{defn}
    \label{def:twist-subgroup}
    Let $\Gamma$ be a simplicial graph on the vertex set $\{v_1,\ldots,v_n\}$,
    where each edge $\{v_i,v_j\}$ is labeled by an even positive integer
    $m_{ij}$. Define the subset $\mathcal{T}_\Gamma = \{T_{ij}^k \mid m_{ij} = 2k\}$
    in $\pbraid_n$. We define the \emph{twist subgroup determined by $\Gamma$} 
    to be the subgroup $\pbraid_\Gamma = \langle \mathcal{T}_\Gamma \rangle$ 
    of $\pbraid_n$.
\end{defn}

Note that $T_{ij} \in \mathcal{T}_\Gamma$ if and only if $s_i$ and $s_j$
    commute in $W_\Gamma$. We refer to the $T_{ij}$ which
    appear in $\mathcal{T}_\Gamma$ as \emph{allowable twists} 
    with respect to $\Gamma$; those which
    do not appear are \emph{forbidden twists}.

The reader may notice that Definition~\ref{def:twist-subgroup} resembles
a similar concept in Coxeter groups and Artin groups, but caution is required.
A subgroup generated by a subset of the standard generators for a Coxeter or 
Artin group is called a \emph{standard parabolic subgroup}, and conjugates of 
these are called \emph{parabolic subgroups}. Tits showed that the
intersection of any to parabolic subgroups in a Coxeter group is itself
a parabolic subgroup \cite{tits74}, and it was shown by Van der Lek that
the analogous property holds for standard parabolic subgroups of Artin groups
\cite{van-der-lek-83}. The more general question for intersections
of arbitrary parabolic subgroups has been a major open problem in the 
study of Artin groups; a resolution of this problem was recently claimed
by OpenAI \cite{openai-parabolics}. Before that, solutions had been
discovered in the following cases:
\begin{itemize}
    \item right-angled Artin groups \cite{DuncanKazachkovRemeslennikov2007};
    \item spherical Artin groups \cite{cumplido19};
    \item FC-type Artin groups (for spherical parabolics) \cite{morris-wright21,MollerParisVarghese2023};
    \item even FC type Artin groups \cite{AntolinFoniqi2022};
    \item some 2-dimensional Artin groups \cite{Blufstein2022};
    \item large type Artin groups, in which $m_{ij} \geq 3$ for all $i\neq j$
    \cite{cumplido23};
    \item Euclidean Artin groups of type $\widetilde{A_n}$ and $\widetilde{C_n}$
    \cite{haettel24, CumplidoGavazziParis2024}.
\end{itemize}
With the above results in mind, it would be tempting to believe that 
twist subgroups in the pure braid group satisfy a similar intersection
property, but this is not the case. We illustrate this phenomenon with
the following two examples.

\begin{example} \label{ex:forbidden-conjugate}
    The pure braid group on 3 strands can be generated by three twists with the
    following presentation: 
    \[
        \pbraid_3 \cong \langle T_{12}, T_{13}, T_{23} \mid 
        T_{12} T_{23} T_{13} = T_{23} T_{13} T_{12} = 
        T_{13} T_{12} T_{23} \rangle.
    \]
    The first equality can be rewritten as
    $T_{13} T_{12} T_{13}^{-1} = T_{23}^{-1} T_{12} T_{23}$,
    and this shows that the twist subgroups 
    $\langle T_{12}, T_{13} \rangle$ and
    $\langle T_{12}, T_{23} \rangle$ have an intersection which
    contains more than just $\langle T_{12} \rangle$. In
    fact, one can show that $\langle T_{12}, T_{13} \rangle \cap
    \langle T_{12}, T_{23} \rangle = \langle\langle T_{12} 
    \rangle\rangle$, the normal closure of the twist $T_{12}$
    in $\pbraid_3$.
\end{example}

The preceding example can be summarized as follows: if $A$ and $B$ are subsets of the
$\binom{n}{2}$ twists generating $\pbraid_n$, then $\langle A \cap B \rangle$ might be
a proper subgroup of $\langle A \rangle \cap \langle B \rangle$.
In fact, this property can hold even if $A$ and $B$ are disjoint.

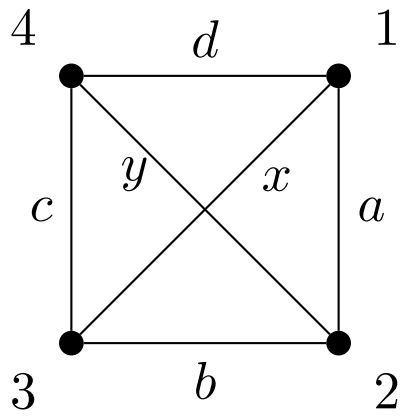
\begin{figure}
    \centering
    \begin{tikzpicture}
        \tikzstyle{dot}=[shape=circle,draw,color=black,fill=black,inner sep=1.5pt]
        \foreach \i in {1,2,3,4} {
            \node[dot] (a\i) at (135-90*\i:1.25cm) {};
            \node () at (135-90*\i:1.7cm) {$\i$};
        }
        \draw (a1) --node[right]{$a$} (a2);
        \draw (a1) --node[above right, xshift=0.25cm]{$x$} (a3);
        \draw (a1) --node[above]{$d$} (a4);
        \draw (a2) --node[below]{$b$} (a3);
        \draw (a2) --node[above left, xshift=-0.25cm]{$y$} (a4);
        \draw (a3) --node[left]{$c$} (a4);
    \end{tikzpicture}
    \caption{This graph records a labeling for the six generators 
    in the twist presentation for $\pbraid_4$; for example, $y = T_{24}$.}
    \label{fig:k4-edge-labels}
\end{figure}

\begin{example} \label{ex:forbidden-commutator}
    In the pure braid group on 4 strands, the twist subgroups 
    $\langle T_{13},T_{24} \rangle$ and $\langle T_{12}, T_{23}, T_{34}, T_{14} \rangle$
    have a nontrivial intersection despite having no generators in common.
    Specifically, this intersection contains the commutator 
    $[T_{13},T_{24}] = T_{13}^{-1} T_{24}^{-1} T_{13} T_{24}$. To see why,
    recall from Lemma~\ref{lem:swing-twist-relation} that the full swing $S_{1234}$ 
    can be represented by the word $T_{12} T_{23} T_{13} T_{34} T_{24} T_{14}$, and all 
    cyclic shifts of this word represent the same element. For easier reading in what
    follows, we write this word as $abxcyd$, where the letters match the edges
    in Figure~\ref{fig:k4-edge-labels}.     
    Then we have the equation 
    \[
        xcydab =
        ydabxc,
    \]
    which can be rearranged to get
    \begin{align*}
        Yx &= dabxcBADYC & \\
         &= dxabcBADYC & (abx = xab) \\
         &= dx(cC)abcBADYC & \\
         &= xcdCabcBADYC & (dxc = xcd) \\
         &= xcdCabcBAD(bB)YC & \\
         &= xcdCabcBADbCBY & (cyb = ybc) \\
         XYxy &= cdCabcBADbCB. &
    \end{align*}
    The left-hand side is the commutator $[x,y]$, and the 
    right-hand side is in $\langle a,b,c,d \rangle$.
    Returning to the original labeling, this means that the 
    twist subgroups $\langle T_{13},T_{24} \rangle$ and
    $\langle T_{12}, T_{23}, T_{34}, T_{14} \rangle$
    have a nontrivial intersection which contains
    the commutator $[T_{13},T_{24}]$.

    As a brief aside, the final line in the displayed
    equation above can be rewritten as a product of
    commutators: $[x,y] = [C,D][BAD,C][C,B]$. It would
    be interesting to further explore this relationship
    in the hopes of finding a more symmetric relationship.
\end{example}

The preceding two examples illustrate some of the 
unexpected behavior that arises when working
with twist subgroups, but there are still a few things
that one can deduce about these groups; we close this
section by discussing two such deductions. To start, Humphries
described the following criterion for determining when a 
twist subgroup of $\pbraid_n$ (an ``$A_{ij}$ subgroup'' 
in \cite{humphries07}) has finite index.

\begin{thm}[\protect{\cite[Theorem~1]{humphries07}}]
    \label{thm:twist-subgroups-finite-index}
    Suppose $\Gamma$ is a complete graph on $n$ vertices 
    such that each edge is labeled by a positive even integer
    $m_{ij} = 2k_{ij} < \infty$, and no two edges with labels
    larger than $2$ share a vertex.
    Then the twist subgroup
    $\pbraid_\Gamma$ is a normal subgroup of $\pbraid_n$
    with finite index $\prod_{i<j} k_{ij}$, and the quotient
    group $\pbraid_n / \pbraid_\Gamma$ is isomorphic to
    the free abelian group $\oplus_{i<j} \mathbb{Z}_{k_{ij}}$.
\end{thm}

In addition, Humphries showed that the subgroups described
in Theorem~\ref{thm:twist-subgroups-finite-index} are the only
twist subgroups of finite index in $\pbraid_n$.

More recently, Cohen and Falk examined a related class of subgroups
called \emph{graphic arrangement groups} \cite{cohen-falk}. In our 
terminology, if $\Gamma$ is a simplicial graph on $n$ vertices and
$\overline{\Gamma}$ is the complement graph of $\Gamma$, then 
the graphic arrangement group associated to $\Gamma$ is the quotient
$\pbraid_n / \langle\langle \mathcal{T}_{\overline{\Gamma}} \rangle\rangle$.

\begin{thm}[\protect{\cite[Theorem~4.2]{cohen-falk}}]
    \label{thm:graphic-arrangement-ses}
    Let $\Gamma$ be a simplicial graph on the vertex set $\{v_1,\ldots,v_n\}$,
    suppose that $v_{n-m+1},\ldots,v_n$ form a complete subgraph
    on $m$ vertices, and let $\Gamma_m$ denote the full subgraph of $\Gamma$
    on the vertex set $v_1,\ldots,v_{n-m}$. If $\phi$ is the function from
    $\pbraid_n$ to $\pbraid_m$ which forgets the first $n-m$ strands, then
    \[
        \begin{tikzcd}
            (\ker\phi)/\langle\langle \mathcal{T}_{\overline{\Gamma}_m} \rangle\rangle
            \arrow[r, hook]
            & \pbraid_n/\langle\langle \mathcal{T}_{\overline{\Gamma}} \rangle\rangle
            \arrow[r, two heads, "\phi"] 
            & \pbraid_m
        \end{tikzcd}
    \]
    is a split short exact sequence.
\end{thm}

The theorem above generalizes the Birman exact sequence in
Definition~\ref{def:birman-exact-sequence}. It would be
very valuable to know whether twist subgroups admit a similar 
semidirect product structure.

\section{The pure Hurwitz action}
\label{sec:pure-hurwitz-action}

Our interest in twist subgroups comes from 
Conjecture~\ref{conj:hurwitz-stab-basic}, in which they are claimed
to be stabilizers for Hurwitz actions on reflection factorizations
for Coxeter elements. In this section, we describe some basic properties
of the Hurwitz action of the pure braid group, as well as some
consequences for its stabilizer. 
Ultimately we are interested in the case where $G$ is a Coxeter group,
but first we treat the case where $G$ is $\mathbb{F}_n$, a free group
of rank $n$.

\begin{figure}
    \centering
    \includegraphics[width=0.8\linewidth]{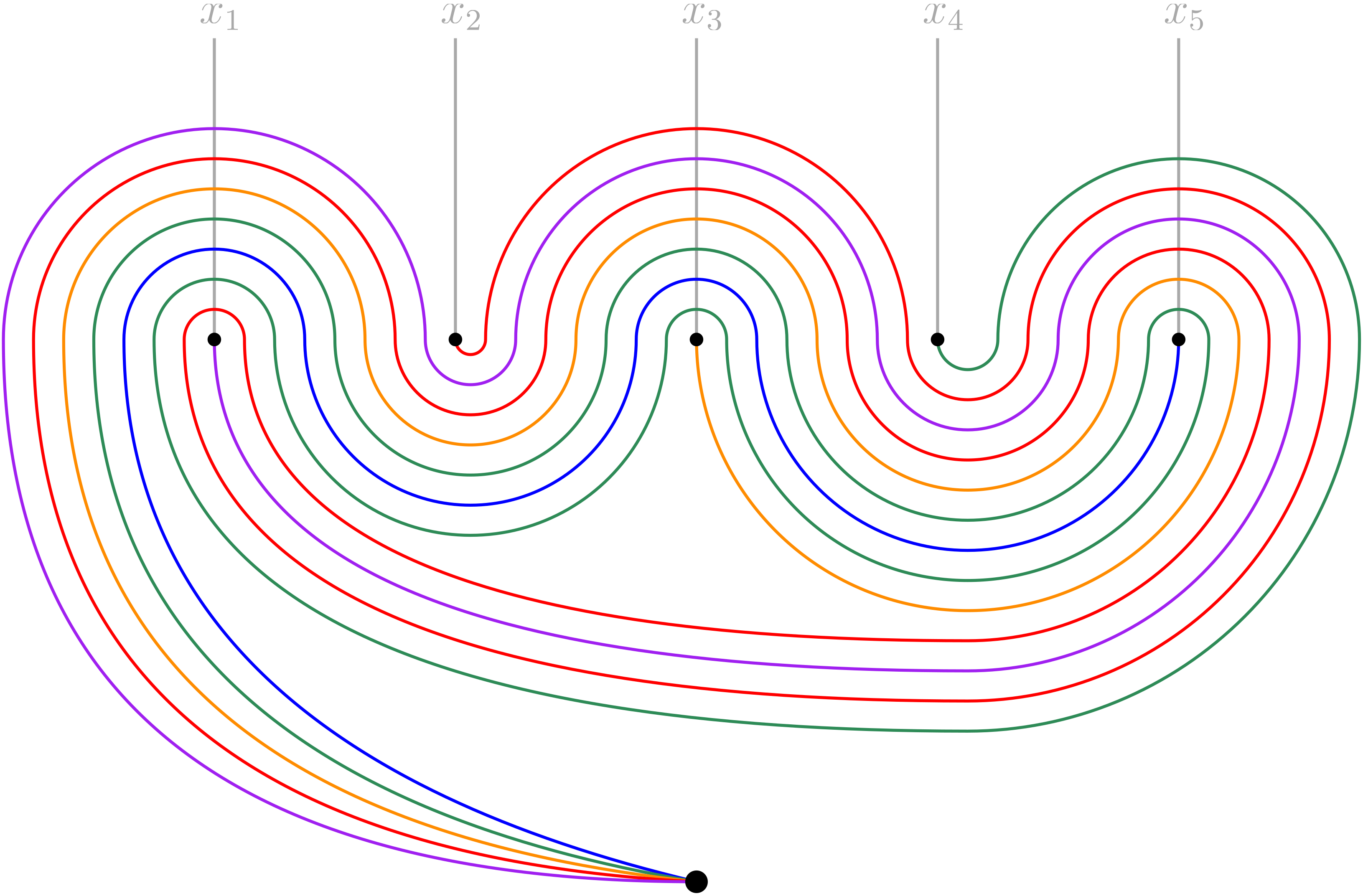}
    \caption{An arc diagram for the swing $S_{135}$
    }
    \label{fig:swing-arcs}
\end{figure}

Recall the definitions of both the Hurwitz action on $\mathbb{F}_n^n$
and the Artin action on $\mathbb{F}_n$ from the introduction.
There is a nice way to view these two braid group actions using
the interpretation of $\braid_n$ as the mapping class group of
the $n$-punctured disk $\mathbf{D}_n$ (see e.g. \cite{kluitmann91, bessis06, obrien26}). Arrange the punctures
$p_1,\ldots, p_n$ from left to right 
along a horizontal line, and
fix a basepoint $q$ on the bottom of the disk. Let
$\alpha_1,\ldots,\alpha_n$ be a collection of embedded arcs in the disk 
such that each $\alpha_i$ begins at $q$ and ends at $p_i$,
and $\alpha_i \cap \alpha_j = q$ for all $i \neq j$. Each arc $\alpha_i$
determines a loop $\gamma_i$ which begins at $q$, follows along $\alpha_i$
until just before reaching $p_i$, makes a small clockwise loop around
$p_i$, then returns along $\alpha_i$ in the reverse direction before
ending at $q$. If we write $\overline{\gamma}_i$ to mean the isotopy class
of $\gamma_i$, then $\overline{\gamma}_1,\ldots,\overline{\gamma}_n$ form
a free basis for the fundamental group 
$\pi_1(\mathbf{D}_n,q) \cong \mathbb{F}_n$, and when a braid $\beta$ acts 
as a mapping class on $\mathbf{D}_n$, $\overline{\gamma}_i$ is sent to
$\overline{\gamma}_i \star \beta$. See Figure~\ref{fig:swing-arcs}
for an illustration when $\beta$ is the swing $S_{135}$.

We can be even more concrete. If $\beta$ induces the permutation
$\sigma \in \sym_n$ on the set of punctures, then 
$\overline{\gamma}_i \star \beta$ is equal to a conjugate
$\overline{\gamma}_{\sigma(i)}^{w_\beta}$, where $w_\beta$ can be
read off in the following manner. For each $i$, draw a vertical line 
$\ell_i$ from $p_i$ to the upper boundary of the disk; then $w_\beta$ is
the word obtained by tracing out the arc $\alpha_i \star \beta$ from 
$q$ to $p_{\sigma(i)}$ and recording $\overline{\gamma}_i$ each time
you pass through $\ell_i$ from right to left, and 
$\overline{\gamma}_i^{-1}$ each time passing in the opposite direction,
then multiplying the recorded letters in reverse order (i.e. multiplying
on the left each time you pass a vertical line).

In the previous section, we saw that the pure braid group can be generated by
twists or by swings. Each of these generators acts on $G^n$ via
a natural formula, which we will develop in the following three statements.
Note that if $\beta$ is an $n$-strand pure braid, then 
$\beta\cdot(g_1,\ldots,g_n)
= (g_1^{h_1},\ldots,g_n^{h_n})$ for some $h_1,\ldots,h_n \in G$.
That is, each strand of $\beta$ returns to its original position, which means
that the initial label of $g_m$ is transformed into the conjugate $g_m^{h_m}$.
As a convenient shorthand, we will simply say that ``$\beta$ sends 
$g_m$ to $g_m^{h_m}$.'' Recall also our conventions for inverses ($A = a^{-1}$),
conjugates ($a^b = Bab$), and commutators ($[a,b] = ABab$).

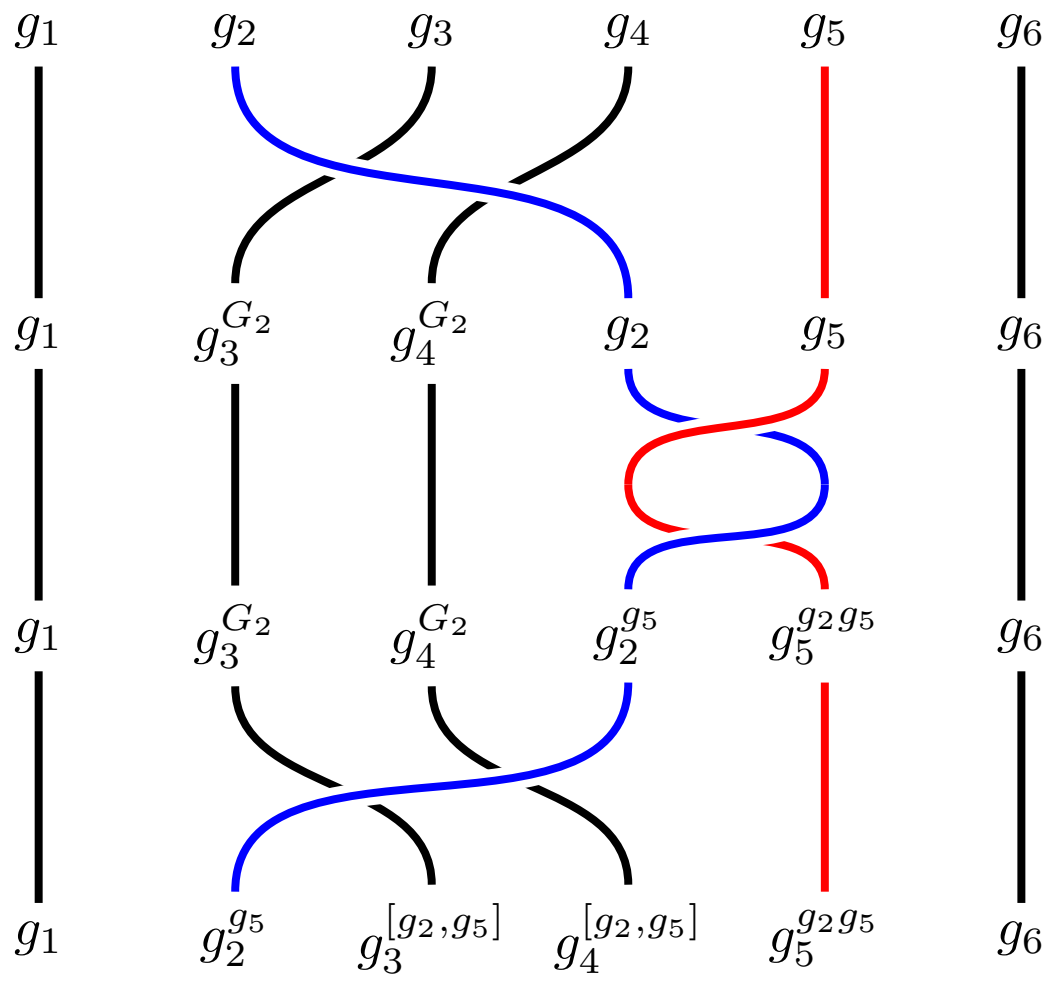
\begin{figure}
    \centering

\begin{tikzpicture}
    \colorlet{colB}{blue}
\colorlet{colG}{green!80!black}
\colorlet{colY}{yellow!70!brown}
\colorlet{colP}{violet}
\colorlet{colO}{orange}
\colorlet{colR}{red}

\colorlet{colW}{white!60!black}
\colorlet{colDelta}{black}
\colorlet{colCox}{black}
\colorlet{colDual}{colG}
\colorlet{colPL}{colO}
\newcommand{\tc}[2]{\textcolor{#1}{#2}}

    \newcommand{\crossingwidth}{1.5pt}
    \newcommand{\x}{1.3}
    \newcommand{\y}{0.4}
    \tikzset{overcross/.style={double, line width=1.5pt, white, double=black, double distance=\crossingwidth}}
    \node (g1a) at (\x,15*\y) {$g_1$};
    \node (g2a) at (2*\x,15*\y) {$g_2$};
    \node (g3a) at (3*\x,15*\y) {$g_3$};
    \node (g4a) at (4*\x,15*\y) {$g_4$};
    \node (g5a) at (5*\x,15*\y) {$g_5$};
    \node (g6a) at (6*\x,15*\y) {$g_6$};
    
    \node (g1b) at (\x,10*\y) {$g_1$};
    \node (g2b) at (2*\x,10*\y) {$g_3^{G_2}$};
    \node (g3b) at (3*\x,10*\y) {$g_4^{G_2}$};
    \node (g4b) at (4*\x,10*\y) {$g_2$};
    \node (g5b) at (5*\x,10*\y) {$g_5$};
    \node (g6b) at (6*\x,10*\y) {$g_6$};

    \node (g1c) at (\x,5*\y) {$g_1$};
    \node (g2c) at (2*\x,5*\y) {$g_3^{G_2}$};
    \node (g3c) at (3*\x,5*\y) {$g_4^{G_2}$};
    \node (g4c) at (4*\x,5*\y) {$g_2^{g_5}$};
    \node (g5c) at (5*\x,5*\y) {$g_5^{g_2g_5}$};
    \node (g6c) at (6*\x,5*\y) {$g_6$};

    \node (g1d) at (\x,0) {$g_1$};
    \node (g2d) at (2*\x,0) {$g_2^{g_5}$};
    \node (g3d) at (3*\x,0) {$g_3^{[g_2,g_5]}$};
    \node (g4d) at (4*\x,0) {$g_4^{[g_2,g_5]}$};
    \node (g5d) at (5*\x,0) {$g_5^{g_2g_5}$};
    \node (g6d) at (6*\x,0) {$g_6$};
    
    \begin{scope}[line width=1.5pt]
        \draw (g1a) -- (g1b) -- (g1c) -- (g1d);
        \draw (g6a) -- (g6b) -- (g6c) -- (g6d);
        \draw[color=colR] (g5a) -- (g5b);
        \draw[color=colR] (g5c) -- (g5d);
        \draw (g3a) to [out=-90, in=90] (g2b);
        \draw (g2b) to [out=-90, in=90] (g2c);
        \draw (g2c) to [out=-90, in=90] (g3d);
        \draw (g4a) to [out=-90, in=90] (g3b);
        \draw (g3b) to [out=-90, in=90] (g3c);
        \draw (g3c) to [out=-90, in=90] (g4d);
        \draw[overcross, double=colB] (g2a) to [out=-90, in=90] (g4b);
        \draw[overcross, double=colB] (g4c) to [out=-90, in=90] (g2d);
        \draw[color=colB] (g4b) to [out=-90, in=90] ($(g5b)!0.5!(g5c)$);
        \draw[color=colR] ($(g4b)!0.5!(g4c)$) to [out=-90, in=90] (g5c);
        \draw[overcross, double=colR] (g5b) to [out=-90, in=90] ($(g4b)!0.5!(g4c)$);
        \draw[overcross, double=colB] ($(g5b)!0.5!(g5c)$) to [out=-90, in=90] (g4c);
    \end{scope}
\end{tikzpicture}

    \caption{An illustration of how the twist $T_{25}$ affects
    $G^6$ via the Hurwitz action.
    }
    \label{fig:twist-formula}
\end{figure}

\begin{prop}
    \label{prop:twist-formula}
    For all $i < j$, the Hurwitz action of 
    the twist $T_{ij}$ on an $n$-tuple $(g_1,\ldots,g_n) \in G^n$ is 
    given by the formula
    \[
        T_{ij} \cdot (g_1,\ldots,g_n) = 
        (g_1,\ldots,g_{i-1},g_i^{g_ig_j}, g_{i+1}^{[g_i,g_j]},\ldots,
        g_{j-1}^{[g_i,g_j]}, g_j^{g_ig_j}, g_{j+1},\ldots,g_n).
    \]
\end{prop}

\begin{proof}
    Using the definition of $T_{ij}$ as a
    product of half-twists, we can see that if $m < i$ or $j < m$,
    then $T_{ij}$ sends $g_m$ to itself via the Hurwitz action as desired. 
    For the other entries, recall that $T_{ij}$ can be broken into three 
    pieces as follows:
    \[
        T_{ij} = (\sigma_i\sigma_{i+1}\cdots\sigma_{j-2})
    (\sigma_{j-1}^2) (\sigma_{j-2}^{-1} \cdots \sigma_{i+1}^{-1} \sigma_i^{-1}).
    \]
    We will apply these three braids in right-to-left
    sequence via the Hurwitz action and keep track of how they affect
    $g_i$, $g_j$, and $g_m$ for an arbitrary choice of $i < m < j$.
    By definition, we can see that
    $\sigma_{j-2}^{-1} \cdots \sigma_{i+1}^{-1} \sigma_i^{-1}$
    sends $g_i$ and $g_j$ to themselves, and it sends $g_m$ 
    to $g_m^{G_i}$. From here, applying $\sigma_{j-1}^2$ sends 
    $g_i$ to $g_i^{g_ig_j}$ and $g_j$ to $g_j^{g_ig_j}$, but leaves
    $g_m^{G_i}$ alone. Finally, $\sigma_i\sigma_{i+1}\cdots\sigma_{j-2}$
    sends $g_i^{g_ig_j}$ and $g_j^{g_ig_j}$ to themselves, and it sends
    $g_m^{G_i}$ to 
    \[
        (g_i^{g_ig_j})^{-1} (g_m^{G_i}) (g_i^{g_ig_j})
        = (G_j G_i g_j g_i) g_m (G_i G_j g_i g_j)
        = g_m^{[g_i,g_j]}.
    \]
    Thus, in total, $T_{ij}$ sends $g_i$ to $g_i^{g_ig_j}$, 
    $g_j$ to $g_j^{g_ig_j}$, and $g_m$ to $g_m^{[g_i,g_j]}$ as desired.
    See Figure~\ref{fig:twist-formula} for an illustration.
\end{proof}

The following lemma expands upon Proposition~\ref{prop:twist-formula}
by examining the product of twists 
$T_{\{a_1,\ldots,a_{k-1}\},a_k} = T_{a_{k-1}a_k} \cdots T_{a_2a_k} T_{a_1a_k}$, which can be viewed as 
a braid in which every strand stays straight except for the $a_k$ strand,
which wraps once each around the strands labeled $a_1,\ldots,a_{k-1}$
before returning to its starting position. This is called a 
\emph{point-pushing braid}; we provide a brief example to motivate the
lemma.

\begin{figure}
    \centering
    \begin{tikzpicture}
        \newcommand{\crossingwidth}{1.5pt}
        \newcommand{\x}{1.5}
        \newcommand{\y}{0.7}
        \tikzset{overcross/.style={double, line width=1.5pt, white, double=black, double distance=\crossingwidth}}
        \node (g1a) at (\x,15*\y) {$g_1$};
        \node (g2a) at (2*\x,15*\y) {$g_2$};
        \node (g3a) at (3*\x,15*\y) {$g_3$};
        \node (g4a) at (4*\x,15*\y) {$g_4$};
        \node (g5a) at (5*\x,15*\y) {$g_5$};
        \node (g6a) at (6*\x,15*\y) {$g_6$};
        \node (g7a) at (7*\x,15*\y) {$g_7$};
        \node (g8a) at (8*\x,15*\y) {$g_8$};
        
        \node (g1b) at (\x,10*\y) {$g_1^{g_8}$};
        \node (g2b) at (2*\x,10*\y) {$g_2^{[g_1,g_8]}$};
        \node (g3b) at (3*\x,10*\y) {$g_3^{[g_1,g_8]}$};
        \node (g4b) at (4*\x,10*\y) {$g_4^{[g_1,g_8]}$};
        \node (g5b) at (5*\x,10*\y) {$g_5^{[g_1,g_8]}$};
        \node (g6b) at (6*\x,10*\y) {$g_6^{[g_1,g_8]}$};
        \node (g7b) at (7*\x,10*\y) {$g_7^{[g_1,g_8]}$};
        \node (g8b) at (8*\x,10*\y) {$g_8^{g_1g_8}$};
        
        \node (g1c) at (\x,5*\y) {$g_1^{g_8}$};
        \node (g2c) at (2*\x,5*\y) {$g_2^{[g_1,g_8]}$};
        \node (g3c) at (3*\x,5*\y) {$g_3^{g_8}$};
        \node (g4c) at (4*\x,5*\y) {$g_4^{[g_1g_3,g_8]}$};
        \node (g5c) at (5*\x,5*\y) {$g_5^{[g_1g_3,g_8]}$};
        \node (g6c) at (6*\x,5*\y) {$g_6^{[g_1g_3,g_8]}$};
        \node (g7c) at (7*\x,5*\y) {$g_7^{[g_1g_3,g_8]}$};
        \node (g8c) at (8*\x,5*\y) {$g_8^{g_1g_3g_8}$};
        
        \node (g1d) at (\x,0) {$g_1^{g_8}$};
        \node (g2d) at (2*\x,0) {$g_2^{[g_1,g_8]}$};
        \node (g3d) at (3*\x,0) {$g_3^{g_8}$};
        \node (g4d) at (4*\x,0) {$g_4^{[g_1g_3,g_8]}$};
        \node (g5d) at (5*\x,0) {$g_5^{[g_1g_3,g_8]}$};
        \node (g6d) at (6*\x,0) {$g_6^{g_8}$};
        \node (g7d) at (7*\x,0) {$g_7^{[g_1g_3g_6,g_8]}$};
        \node (g8d) at (8*\x,0) {$g_8^{g_1g_3g_6g_8}$};
        
        \begin{scope}[line width=1.5pt]
            \draw (g1a) -- ($(g1a)!0.5!(g1b)$);
            \foreach \i in {2,...,7} {
                \draw (g\i a) -- (g\i b);
            }
            \draw[overcross] (g8a) to [looseness=0.25, out=-90, in=90] 
            (0.5*\x,12.5*\y);
            \draw[overcross] (0.5*\x,12.5*\y) to [looseness=0.25, out=-90, in=90] (g8b);
            \draw[overcross] ($(g1a)!0.5!(g1b)$) -- (g1b);

            \draw (g1b) -- (g1c) -- (g1d);
            \draw (g2b) -- (g2c) -- (g2d);

            \draw (g3b) -- ($(g3b)!0.5!(g3c)$);
            \foreach \i in {4,...,7} {
                \draw (g\i b) -- (g\i c);
            }
            \draw[overcross] (g8b) to [looseness=0.35, out=-90, in=90] 
            (2.5*\x,7.5*\y);
            \draw[overcross] (2.5*\x,7.5*\y) to [looseness=0.35, out=-90, in=90] (g8c);
            \draw[overcross] ($(g3b)!0.5!(g3c)$) -- (g3c);

            \draw (g3c) -- (g3d);
            \draw (g4c) -- (g4d);
            \draw (g5c) -- (g5d);

            \draw (g6c) -- ($(g6c)!0.5!(g6d)$);
            \draw (g7c) -- (g7d);
            \draw[overcross] (g8c) to [looseness=0.5, out=-90, in=90] 
            (5.5*\x,2.5*\y);
            \draw[overcross] (5.5*\x,2.5*\y) to [looseness=0.5, out=-90, in=90] (g8d);
            \draw[overcross] ($(g6c)!0.5!(g6d)$) -- (g6d);
            
        \end{scope}
    \end{tikzpicture}
    \caption{An illustration of how the point-pushing twist 
    $T_{136,8} = T_{68}T_{38}T_{18}$ affects $G^8$ via the Hurwitz action.
    }
    \label{fig:point-pushing-formula}
\end{figure}
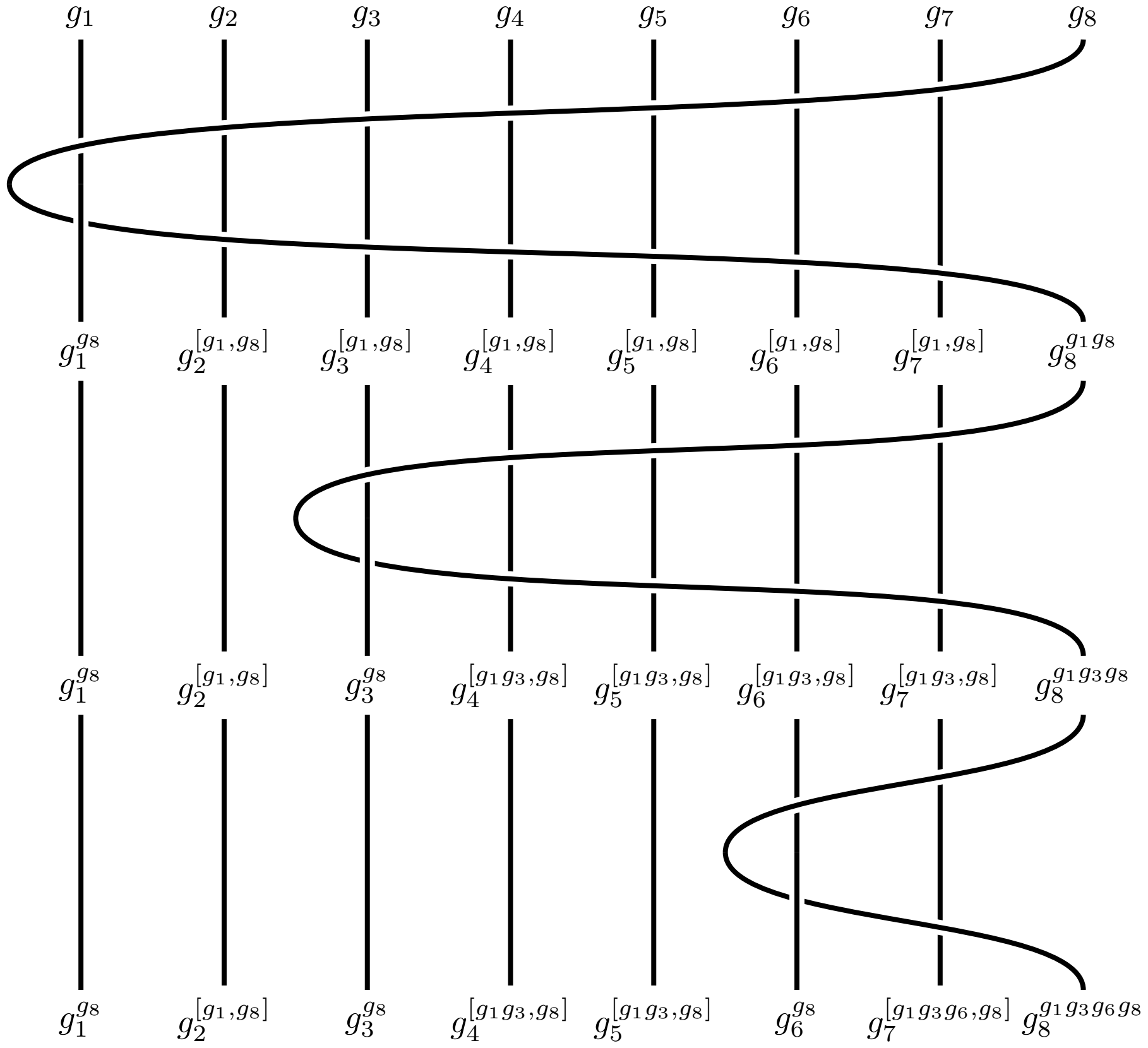

\begin{figure}
    \centering
    \includegraphics{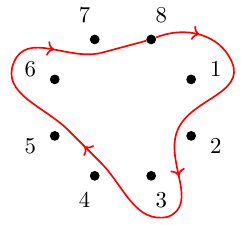}
    \caption{The twist $T_{136,8} = T_{68}T_{38}T_{18}$ can be
    viewed as a point-pushing mapping class of the $n$-punctured disk,
    determined by a motion of the 8th puncture as illustrated.
    }
    \label{fig:point-pushing-top-view}
\end{figure}

\begin{example}
    Using Proposition~\ref{prop:twist-formula} three times,
    the twist $T_{136,8} = T_{68}T_{38}T_{18}$ acts on $G^8$ via the
    Hurwitz action by sending $(g_1,\ldots,g_8)$ to 
    \[
        \left(
        g_1^{g_8},\ g_2^{[g_1,g_8]},\ g_3^{g_8},\ 
        g_4^{[g_1g_3,g_8]},\ g_5^{[g_1g_3,g_8]},\
        g_6^{g_8}\ g_7^{[g_1g_3g_6,g_8]},\ g_8^{g_1g_3g_6g_8}
        \right).
    \]
    See Figure~\ref{fig:point-pushing-formula} for a step-by-step diagram
    and Figure~\ref{fig:point-pushing-top-view} for a top-down view 
    as a point-pushing mapping class of the $n$-punctured disk.
\end{example}   

\begin{lem}
    \label{lem:point-pushing-formula}
    Let $1 \leq a_1 < \cdots < a_k \leq n$ with $k \geq 2$, and
    define $B = \{a_1,\ldots,a_{k-1}\}$.
    Then for all $(g_1,\ldots,g_n) \in G^n$, we have 
    $T_{B,a_k} \cdot (g_1,\ldots,g_n)
    = (g_1^{h_1},\ldots,g_n^{h_n})$,
    where 
    \[
        h_m = \begin{cases}
            g_{a_k} & \text{if } m\in \{a_1,\ldots,a_{k-1}\} \\
            g_{a_1}g_{a_2}\cdots g_{a_k} & \text{if } m = a_k \\
            [g_{a_1}\cdots g_{a_i},g_{a_k}] & \text{if } a_i < m < a_{i+1} \\
            1 & \text{if } m < a_1 \text{ or } a_k < m.
        \end{cases}
    \]
\end{lem}

\begin{proof}
    The proof is by induction on $k$. When $k=2$, the claim follows from 
    Proposition~\ref{prop:twist-formula}. Now, suppose the claim
    holds for $k-1$. If $\mathbf{g} = (g_1,\ldots,g_n)$, then
    \[
        T_{a_{k-1}a_k} \cdots T_{a_2a_k} T_{a_1a_k} \cdot \mathbf{g}
        = (T_{a_{k-1}a_k} \cdots T_{a_2a_k})\cdot (T_{a_1a_k} \cdot \mathbf{g})
    \]   
    and we know by Proposition~\ref{prop:twist-formula} again that
    $T_{a_1a_k}$ sends $g_m$ to $g_m^{e_m}$, where
    \[
        e_m = \begin{cases}
            g_{a_1}g_{a_k} & \text{if } m \in \{a_1,a_k\} \\
            [g_{a_1},g_{a_k}] & \text{if } a_1 < m < a_k \\
            1 & \text{if } m < a_1 \text{ or } a_k < m.
        \end{cases}
    \]
    By the inductive hypothesis, $T_{a_{k-1}a_k} \cdots T_{a_2a_k}$ then takes
    $g_m^{e_m}$ to $g_m^{h_m}$, where
    \[
        h_m = \begin{cases}
            e_m g_{a_k}^{e_{a_k}} & \text{if } m\in \{a_2,\ldots,a_{k-1}\} \\
            e_m g_{a_2}^{e_{a_2}} \cdots g_{a_k}^{e_{a_k}} & \text{if } m = a_k \\
            e_m [g_{a_2}^{e_{a_2}}\cdots g_{a_i}^{e_{a_i}},g_{a_k}^{e_{a_k}}] & \text{if } a_i < m < a_{i+1} \\
            e_m  & \text{if } m < a_2 \text{ or } a_k < m.
        \end{cases}
    \]
    From here we can work case by case. 

    First, if $m < a_1$ or $a_k < m$, then 
    $T_{a_{k-1}a_k} \cdots T_{a_2a_k} T_{a_1a_k}$ sends $g_m$ to    
    itself. Also, when $m = a_1$, we see that $T_{a_1a_k}$ sends $g_{a_1}$ to 
    $g_{a_1}^{e_{a_1}} = g_{a_1}^{g_{a_1}g_{a_k}} = g_{a_1}^{g_{a_k}}$, which 
    $T_{a_{k-1}a_k} \cdots T_{a_2a_k}$ then sends to itself.

    Next, suppose $m \in \{a_2,\ldots,a_{k-1}\}$. As described above, 
    $T_{a_{k-1}a_k} \cdots T_{a_2a_k} T_{a_1a_k}$ sends $g_m$ to 
    $g_m^{h_m}$, where
    \begin{align*}
        h_m &= e_m g_{a_k}^{e_{a_k}} \\
        &= [g_{a_1},g_{a_k}]g_{a_k}^{g_{a_1}g_{a_k}} \\
        &= (G_{a_1} G_{a_k} g_{a_1} g_{a_k}) (G_{a_k} G_{a_1} g_{a_k} g_{a_1} g_{a_k}) \\
        &= g_{a_k}
    \end{align*}
    as desired.

    When $m = a_k$, we have that
    $T_{a_{k-1}a_k} \cdots T_{a_2a_k} T_{a_1a_k}$ sends $g_{a_k}$
    to $g_{a_k}^{h_{a_k}}$, where
    \begin{align*}
        h_{a_k} &= e_{a_k} g_{a_2}^{e_{a_2}} \cdots g_{a_k}^{e_{a_k}} \\
        &= g_{a_1}g_{a_k}(g_{a_2}^{[g_{a_1},g_{a_k}]} g_{a_3}^{[g_{a_1},g_{a_k}]} \cdots
        g_{a_{k-1}}^{[g_{a_1},g_{a_k}]} g_{a_k}^{g_{a_1}g_{a_k}}) \\
        &= g_{a_1}g_{a_k}[g_{a_1},g_{a_k}]^{-1} g_{a_2} g_{a_3} \cdots g_{a_{k-1}}
        [g_{a_1},g_{a_k}](g_{a_1}g_{a_k})^{-1} g_{a_k} (g_{a_1}g_{a_k}) \\ 
        &= g_{a_k} g_{a_1} g_{a_2} g_{a_3} \cdots g_{a_{k-1}} g_{a_k},
    \end{align*}
    and since the initial $g_{a_k}$ in the exponent $h_{a_k}$ can be absorbed into the
    base, we have overall that $g_{a_k}$ is sent by $T_{a_{k-1}a_k} \cdots T_{a_2a_k} T_{a_1a_k}$
    to $g_{a_k}^{g_{a_1}\cdots g_{a_k}}$.

    For the final case, suppose that $a_i < m < a_{i+1}$. As above, 
    $T_{a_{k-1}a_k} \cdots T_{a_2a_k} T_{a_1a_k}$ sends $g_m$ to
    $g_m^{h_m}$, where
    \begin{align*}
        h_m &= e_m [g_{a_2}^{e_{a_2}}\cdots g_{a_i}^{e_{a_i}},g_{a_k}^{e_{a_k}}] \\
        &= [g_{a_1},g_{a_k}] [g_{a_2}^{[g_{a_1},g_{a_k}]} \cdots g_{a_i}^{[g_{a_1},g_{a_k}]},
        g_{a_k}^{g_{a_1}g_{a_k}}] \\
        &= [g_{a_1},g_{a_k}] G_{a_i}^{[g_{a_1},g_{a_k}]} \cdots G_{a_2}^{[g_{a_1},g_{a_k}]}
        G_{a_k}^{g_{a_1}g_{a_k}} g_{a_2}^{[g_{a_1},g_{a_k}]} \cdots g_{a_i}^{[g_{a_1},g_{a_k}]}
        g_{a_k}^{g_{a_1}g_{a_k}} \\
        &= (G_{a_i} \cdots G_{a_2}) [g_{a_1},g_{a_k}] G_{a_k}^{g_{a_1} g_{a_k}}
        [g_{a_1},g_{a_k}]^{-1} (g_{a_2} \cdots g_{a_i}) [g_{a_1},g_{a_k}]
        g_{a_k}^{g_{a_1} g_{a_k}} \\
        &= (G_{a_i} \cdots G_{a_2}) G_{a_1} G_{a_k} g_{a_1}
        (g_{a_2} \cdots g_{a_i})g_{a_k} \\
        &= [g_{a_1}g_{a_2} \cdots g_{a_i},g_{a_k}]
    \end{align*}
    as expected.

    Therefore, the claim holds for all values of $k$ and the proof is complete.
\end{proof} 

We are now ready to treat the Hurwitz action of a swing. We begin with a 
motivating example.

\begin{example}
    The swing $S_{135}$ can be written as the product of three twists:
    $S_{135} = T_{13}T_{35}T_{15}$. Applying Proposition~\ref{prop:twist-formula}
    three times, we see that
    \[
        S_{135} \cdot (x_1, x_2, x_3, x_4, x_5, x_6) =
        \left( 
            x_1^{x_1x_3x_5},\ x_2^{[x_1,x_3x_5]},\ x_3^{x_1x_3x_5},\ 
            x_4^{[x_1x_3,x_5]},\  x_5^{x_1x_3x_5},\ x_6
        \right)
    \]
    as illustrated in the arc diagram in Figure~\ref{fig:swing-arcs}.
    It is also useful to note that we can pull the common exponent
    $x_1 x_3 x_5$ out of the $6$-tuple to obtain
    \[
        S_{135} \cdot (x_1, x_2, x_3, x_4, x_5, x_6) =
        \left(
            x_1,\ x_2^{X_1X_5X_3},\ x_3,\ x_4^{X_3X_1X_5},\ 
            x_5,\ x_6^{X_5X_3X_1}
        \right)^{x_1x_3x_5},
    \]
    observing that all three cyclic shifts of the word $X_5 X_3 X_1$ 
    appear as exponents.
\end{example}

\begin{thm}[Theorem~\ref{mainthm:twist-swing-formulas}]
    \label{thm:twist-swing-formulas}
    Let $A = \{a_1,\ldots,a_k\}$ with $1 \leq a_1 < \cdots < a_k \leq n$.
    Then the swing $S_A$ acts on $G^n$ by the formula 
    $S_A \cdot (g_1,\ldots,g_n) = (g_1^{h_1},\ldots,g_n^{h_n})$,
    where
    \[
        h_m = \begin{cases}
            g_{a_1} g_{a_2} \cdots g_{a_k} & \text{if } m \in A \\
            [g_{a_1} \cdots g_{a_i}, g_{a_{i+1}}\cdots g_{a_k}] & \text{if } 
            a_i < m < a_{i+1} \\
            1 & \text{if } m < a_1 \text{ or } a_k < m.
        \end{cases}
    \]
\end{thm}

\begin{proof}
    The proof is by induction on $k$. When $k = 2$, $S_A$ is 
    simply the twist $T_{a_1a_2}$, and the claim follows from
    Proposition~\ref{prop:twist-formula}. Suppose the claim
    holds for $k-1$ and observe that 
    $S_A = S_B \circ (T_{a_{k-1}a_k} \cdots T_{a_2a_k} T_{a_1a_k})$
    where $B = \{a_1,\ldots,a_{k-1}\}$.
    By Lemma~\ref{lem:point-pushing-formula}, 
    $T_{a_{k-1}a_k} \cdots T_{a_2a_k} T_{a_1a_k}$ takes $g_m$
    and sends it to $g_m^{e_m}$, where
    \[
        e_m = \begin{cases}
            g_{a_k} & \text{if } m\in B \\
            g_{a_1}g_{a_2}\cdots g_{a_k} & \text{if } m = a_k \\
            [g_{a_1}\cdots g_{a_i},g_{a_k}] & \text{if } a_i < m < a_{i+1} \\
            1 & \text{if } m < a_1 \text{ or } a_k < m.
        \end{cases}
    \]
    From there, $S_B$ sends $g_m^{e_m}$ to $g_m^{h_m}$, where
    \[
        h_m = \begin{cases}
            e_m g_{a_1}^{e_{a_1}} g_{a_2}^{e_{a_2}} \cdots g_{a_{k-1}}^{e_{k-1}} & \text{if } m \in B \\
            e_m [g_{a_1}^{e_{a_1}} \cdots g_{a_i}^{e_{a_i}}, g_{a_{i+1}}^{e_{a_{i+1}}}\cdots g_{a_{k-1}}^{e_{a_{k-1}}}] & \text{if } 
            a_i < m < a_{i+1} < a_k \\
            e_m & \text{if } m < a_1 \text{ or } a_k \leq m
        \end{cases}
    \]
    by the inductive hypothesis. From here, we break the proof into cases.

    First, if $m < a_1$ or $a_k < m$, then it is straightforward to see that
    $S_A$ sends $g_m$ to itself, meaning that $h_m = 1$.

    Next, when $m \in B$, we see that
    $S_A$ sends $g_{m}$ to $g_{m}^{h_{m}}$, where
    \begin{align*}
        h_{m} &= e_{m} g_{a_1}^{e_{a_1}} g_{a_2}^{e_{a_2}} \cdots g_{a_{k-1}}^{e_{k-1}} \\
        &= g_{a_k} g_{a_1}^{g_{a_k}} g_{a_2}^{g_{a_k}} \cdots g_{a_{k-1}}^{g_{a_k}} \\
        &= g_{a_1} g_{a_2} \cdots g_{a_k}.
    \end{align*}
    Similarly, if $m = a_k$, then $g_{a_k}$ is 
    sent to $g_{a_k}^{h_{a_k}} = g_{a_k}^{e_{a_k}} = 
    g_{a_k}^{g_{a_1}g_{a_2}\cdots g_{a_k}}$. Thus, the claim
    holds when $m \in A$.

    Finally, suppose that $a_i < m < a_{i+1}$. Then 
    $S_A$ sends $g_m$ to $g_m^{h_m}$, where
    \begin{align*}
        h_m &= e_m [g_{a_1}^{e_{a_1}} \cdots g_{a_i}^{e_{a_i}}, g_{a_{i+1}}^{e_{a_{i+1}}}\cdots g_{a_{k-1}}^{e_{a_{k-1}}}] \\
        &= [g_{a_1}\cdots g_{a_i},g_{a_k}] 
        [g_{a_1}^{g_{a_k}} \cdots g_{a_i}^{g_{a_k}}, g_{a_{i+1}}^{g_{a_k}}\cdots g_{a_{k-1}}^{g_{a_k}}] \\
        &= [g_{a_1}\cdots g_{a_i},g_{a_k}] 
        [g_{a_1} \cdots g_{a_i}, g_{a_{i+1}} \cdots g_{a_{k-1}}]^{g_{a_k}} \\
        &= (G_{a_i}\cdots G_{a_1}) G_{a_k} 
        (G_{a_{k-1}}\cdots G_{a_{i+1}}) (g_{a_1}\cdots g_{a_i}) (g_{a_{i+1}}\cdots
        g_{a_{k-1}}) g_{a_k} \\
        &= [g_{a_1} \cdots g_{a_i}, g_{a_{i+1}}\cdots g_{a_k}]
    \end{align*}
    as desired, and this completes the proof.
\end{proof}

\section{Hurwitz stabilizers}
\label{sec:hurwitz-stabilizers}

Recall from the introduction that if $G$ is a group
and $\mathbf{g} \in G^n$, then the \emph{Hurwitz stabilizer}
$\Stab_{\Hur}(G,\mathbf{g})$ is the subgroup of 
$\braid_n$ consisting of all braids which fix $\mathbf{g}$
under the Hurwitz action. In this section we will present
a few properties of these stabilizers. 

We begin with a motivating example for which $\Stab_{\Hur}(G,\mathbf{g})$ can easily be computed.
Recall that a (finitely generated) \emph{marked group} $(G,\bs)$ is 
a group $G$ with a fixed choice of (finite) ordered generating set 
$\bs = (s_1,\ldots,s_n) \in G^n$.

\begin{example}
    \label{ex:abelian-stabilizer}
    Let $(G,\bs)$ be a marked abelian group such that 
    $\bs = (s_1,\ldots,s_n)$ has distinct entries. 
    Since $G$ is abelian, each standard generator
    $\sigma_i \in \braid_n$ acts on $\bs$ just by swapping the 
    entries indexed $i$ and $i+1$, and so the action by 
    $\braid_n$ simplifies to an action by the symmetric
    group $\sym_n$. In other words,
    the Hurwitz stabilizer $\Stab_{\Hur}(G,\bs)$ is
    the pure braid group $\pbraid_n$.
\end{example}

More generally, it is often difficult to give a precise
characterization for a Hurwitz stabilizer. We can, however,
see that surjective homomorphisms between groups
lead to injections of the corresponding Hurwitz stabilizers
in the following sense. 

\begin{rem}
    \label{rem:quotient-hurwitz-action}
    Suppose $\phi \colon G \to H$ is a group homomorphism, and 
    note that there is a natural extension $\Phi \colon G^n \to H^n$
    given by applying $\phi$ to each coordinate. If 
    $\mathbf{g} = (g_1, g_2, \ldots, g_n) \in G^n$, then 
    \begin{align*}
        \Phi(\sigma_i \cdot \mathbf{g})
        &= \Phi(g_1,\ldots,g_{i-1}, g_{i+1}, g_{i+1}^{-1}g_ig_{i+1}, g_{i+2},\ldots,g_n) \\
        &= (\phi(g_1),\ldots,\phi(g_{i-1}), \phi(g_{i+1}), \phi(g_{i+1})^{-1}\phi(g_i)\phi(g_{i+1}), \phi(g_{i+2}),\ldots,\phi(g_n)) \\
        &= \sigma_i \cdot \Phi(\mathbf{g})
    \end{align*}
    for all $i$; by similar reasoning, $\Phi(\sigma_i^{-1} \cdot \mathbf{g}) =
    \sigma_i^{-1}\cdot \Phi(\mathbf{g})$ as well. Thus, if $\beta$ is an
    $n$-strand braid with $\beta \cdot \mathbf{g} = \mathbf{g}$, we have
    $\Phi(\mathbf{g}) = \Phi(\beta \cdot \mathbf{g}) = \beta \cdot \Phi(\mathbf{g})$. 
\end{rem}

\begin{lem}
    \label{lem:stabilizer-subgroups}
    Let $(G,\bs)$ and $(H,\bt)$ be marked groups
    with $\bs = (s_1,\ldots,s_n) \in G^n$
    and $\bt = (t_1,\ldots,t_n) \in H^n$.
    If there is a surjective homomorphism $\phi \colon G \to H$ 
    with $\phi(s_i) = t_i$ for all $i$, then
    $\Stab_{\Hur}(G,\bs) \leq \Stab_{\Hur}(H,\mathbf{t})$.
\end{lem}

\begin{proof}
    Let $\Phi \colon G^n \to H^n$ be the homomorphism obtained
    by applying $\phi$ in each coordinate.
    By Remark~\ref{rem:quotient-hurwitz-action}, if
    $\beta$ is a braid with $\beta \cdot \bs = \bs$, then
    \[
        \beta \cdot \bt = \beta \cdot \Phi(\bs)
        = \Phi(\beta \cdot \bs) = \Phi(\bs) = \bt,
    \]
    which means that $\Stab_{\Hur}(G,\bs) \leq \Stab_{\Hur}(H,\bt)$.
\end{proof}

Motivated by Example~\ref{ex:abelian-stabilizer} and 
Lemma~\ref{lem:stabilizer-subgroups}, we now define a class of 
marked groups for which the Hurwitz stabilizer lies in the pure braid group.

\begin{defn}
    \label{def:pure-marked-group}
    A \emph{pure marked group} $(G,\bs)$ is a marked group 
    that admits a surjective homomorphism onto an abelian 
    group which restricts to an injection on the entries of $\bs$.
\end{defn}

Since any homomorphism from $G$ to an abelian group
must factor through the abelianization map 
$\pi_{\text{ab}} \colon G \to G^{\text{ab}}$,
determining whether $(G,\bs)$ is a pure marked group amounts to
checking whether $\pi_{\text{ab}}$ is injective on the entries 
of $\bs$. 

\begin{example}
    \label{ex:pure-marked-fundamental-group}
    Let $X$ be a path-connected topological space and recall that the 
    fundamental group $\pi_1(X)$ abelianizes to the first 
    homology group $H_1(X)$. If there are loops
    $s_1,\ldots,s_n$ with a common basepoint 
    which generate $\pi_1(X)$ such that
    $s_i$ and $s_j$ are non-homologous if $i \neq j$,
    then $(\pi_1(X),\bs)$ is a pure marked group, where
    $\bs = (s_1,\ldots,s_n)$. In particular, if $\Sigma_g$ is a 
    closed orientable surface of genus $g$, then the surface group
    $\pi_1(\Sigma_g)$ can be generated by $2g$ isotopy classes of 
    pairwise non-homologous loops, so surface groups with their
    usual (ordered) generating sets are examples of pure marked groups.
\end{example}

Recall from the introduction that a Coxeter group $W_\Gamma$ 
(or an Artin group $A_\Gamma$)
with ordered generating set $\bs = (s_1,\ldots,s_n)$ 
is defined by a choice of $m_{ij}$ in $\{2,3,\ldots\}\cup\{\infty\}$ 
for all $1 \leq i < j \leq n$. A Coxeter group (or Artin group)
is \emph{even} if $m_{ij}$ is always either an even integer or
$\infty$; in this article, these are the most important examples
of pure marked groups.

\begin{lem}
    \label{lem:coxeter-pure-marked-group}
    Let $W_\Gamma$ be an even Coxeter group with standard ordered 
    generating set $\bs = (s_1,\ldots,s_n)$. Then $(W_\Gamma,\bs)$
    is a pure marked group. 
\end{lem}

\begin{proof}
    Let $\pi_{\text{ab}} \colon W_{\Gamma} \to W_{\Gamma}^{\text{ab}}$
    be the abelianization map for an arbitrary Coxeter group $W_\Gamma$.
    All relations in $W_\Gamma$ are of the form $s_i^2 = 1$ or 
    $(s_is_j)^{m_{ij}} = 1$. In the abelianization, these
    become $\pi_{\text{ab}}(s_i)^2 = 1$ and
    $\pi_{\text{ab}}(s_i)^{m_{ij}}\pi_{\text{ab}}(s_j)^{m_{ij}}=1$.
    If $m_{ij}$ is odd, then these new relations imply that
    $\pi_{\text{ab}}(s_i) = \pi_{\text{ab}}(s_j)$, but if $m_{ij}$
    is even, the only relation between $\pi_{\text{ab}}(s_i)$ and
    $\pi_{\text{ab}}(s_j)$ is that they commute. It follows that
    if $W_\Gamma$ is an even Coxeter group, then
    $W_{\Gamma}^{\text{ab}}$ is isomorphic to $(\mathbb{Z}/2\mathbb{Z})^n$
    with $\pi_{\text{ab}}$ injective on the generators, meaning that
    $(W_{\Gamma},\bs)$ is a pure marked group.
\end{proof}

Suppose $(G,\bs)$ and $(H,\bt)$ are marked groups.
If $\psi \colon G \to H$ is a surjective homomorphism with 
$\bs = (s_1,\ldots,s_n)$ and $\bt = (\psi(s_1),\ldots,\psi(s_n))$,
and if $(H,\bt)$ is a pure marked group, then $(G,\bs)$ must be as well by
Definition~\ref{def:pure-marked-group}. 
In particular, the canonical quotient map $A_\Gamma \to W_\Gamma$ implies
that even Artin groups with their standard
ordered generating sets are also examples of pure marked groups.

\begin{lem}
    \label{lem:pure-marked-group-stabilizer}
    If $(G,\bs)$ is a pure marked group, then
    $\Stab_{\Hur}(G,\bs) \leq \pbraid_n$.
\end{lem}

\begin{proof}
    Let $\pi_{\text{ab}} \colon G \to G^{\text{ab}}$ be as above and let 
    $\bs^{\text{ab}} = (\pi_{\text{ab}}(s_1),\ldots,\pi_{\text{ab}}(s_n))$.
    Since $\pi_{\text{ab}}$ is a surjective homomorphism, 
    $\Stab_{\Hur}(G,\bs) \leq \Stab_{\Hur}(G^{\text{ab}},\bs^{\text{ab}})$
    by Lemma~\ref{lem:stabilizer-subgroups}.
    Since $(G,\bs)$ is a pure marked group, $\bs^{\text{ab}}$ has distinct entries,
    so by Example~\ref{ex:abelian-stabilizer},
    $\Stab_{\Hur}(G^{\text{ab}},\bs^{\text{ab}}) \cong \pbraid_n$ and
    the proof is complete. 
\end{proof}

For the remainder of this section we will describe what we know about
the stabilizer of the Hurwitz action on reflection factorizations of
Coxeter elements in even Coxeter groups.

\begin{lem}
    \label{lem:art-subgroup-cox}
    Let $\Gamma$ be a simplicial graph with even edge labels.
    Then we have
    \[
        \langle \mathcal{T}_\Gamma \rangle \leq 
        \Stab_{\Hur}(A_\Gamma,\bx) \leq
        \Stab_{\Hur}(W_\Gamma,\bs) \leq
        \pbraid_n.
    \]
    Consequently, if Conjecture~\ref{conj:hurwitz-stab-basic} is true, then 
    $\Stab_{\Hur}(A_\Gamma,\bx) = \Stab_{\Hur}(W_\Gamma,\bs)$.
\end{lem}

\begin{proof}
    The first inequality follows from the twist formula in 
    Theorem~\ref{thm:twist-swing-formulas}. As for the second 
    inequality, recall that there is a canonical 
    surjective homomorphism $\phi \colon A_\Gamma \to W_\Gamma$.
    By Remark~\ref{rem:quotient-hurwitz-action}, if 
    $\beta$ is a braid with $\beta \cdot \bs = \bs$, then
    \[\beta \cdot \bx = \beta \cdot \Phi(\bs) = \Phi(\beta \cdot \bs) = \Phi(\bs) = \bx,\]
    so $\Stab_{\Hur}(A_\Gamma,\bx) \leq \Stab_{\Hur}(W_\Gamma,\bs)$.
    Finally, we know that $(W_\Gamma,\bs)$ is a pure marked group
    by Lemma~\ref{lem:coxeter-pure-marked-group}, which implies
    the last inequality by Lemma~\ref{lem:pure-marked-group-stabilizer}.
\end{proof}

One important consequence of \Cref{lem:art-subgroup-cox} is that to prove \Cref{conj:hurwitz-stab-basic}, it is sufficient to show that $\Stab_{\Hur}(W_\Gamma,\bdelta) \leq  \langle \mathcal{T}_\Gamma \rangle $. The following remarks illustrate the challenge of proving the conjecture, by giving examples of elements in $\Stab_{\Hur}(W_\Gamma,\bdelta)$ which are written as products on elements of $\mathcal{T}_\Gamma $ in unintuitive ways. 

\begin{rem}
    In view of the Hurwitz action, Example~\ref{ex:forbidden-conjugate}
    produces some unexpected behavior. Let 
    $\Gamma$ be the graph on vertex set $\{v_1,v_2,v_3\}$
    with edges connecting $v_1$ to $v_2$ and $v_1$ to $v_3$, both labeled
    $2$, i.e. in $W_\Gamma$, the generator $s_1$ commutes with 
    generators $s_2$ and $s_3$. Then $T_{23}$ is a forbidden twist for 
    $W_\Gamma$, yet it appears in the word 
    $T_{23}^{-1} T_{12} T_{23} = T_{13} T_{12} T_{13}^{-1}$, 
    which stabilizes $\bs = (s_1, s_2, s_3)$. 
\end{rem}

\begin{rem}
    Again, Example~\ref{ex:forbidden-commutator} produces some
    unusual results with regard to the Hurwitz action: it is possible
    for the commutator of two forbidden twists to stabilize a
    reflection factorization of a Coxeter element.
    Specifically, let $\Gamma$ be the graph on vertex set 
    $\{v_1,v_2,v_3,v_4\}$ with four edges connecting the vertices
    in a cycle: $v_1$ to $v_2$ to $v_3$ to $v_4$ and back to $v_1$.
    Then the righthand side of the equation
    \[
        [T_{13}, T_{24}] = T_{34}T_{14}T_{34}^{-1}T_{12}T_{23}T_{34}T_{23}^{-1}T_{12}^{-1}T_{14}^{-1}T_{23}T_{34}^{-1}T_{23}^{-1}.
    \]
    from Example~\ref{ex:forbidden-commutator} is a product of
    commuting twists with respect to $W_\Gamma$, meaning that
    the commutator $[T_{13}, T_{24}]$ lies in the stabilizer as
    well. Omitting the details, one can also show that this is the only 
    way to have a ``forbidden commutator''; if $T_{13}$ and $T_{24}$ 
    are forbidden twists for $W_\Gamma$ and if 
    $[T_{13},T_{24}]$ stabilizes the reflection factorization 
    $(s_1, s_2, s_3, s_4)$, then $\Gamma$ contains is the four-cycle
    graph described above.
\end{rem}

One natural question about Hurwitz stabilizers of even Coxeter groups is to ask about the relationship between $\Stab_{\Hur}(W_\Gamma,\bdelta)$ and $\Stab_{\Hur}(W_\Gamma',\bdelta)$, where $\Gamma'$ is the graph $\Gamma$ with one vertex removed. Because $\Stab_{\Hur}(W_\Gamma,\bdelta)$  is well understood with graphs with one or two vertices, one might try to prove \Cref{conj:hurwitz-stab-basic} via induction on the number of vertices in the graph. Considering that pure braid groups $\pbraid_n$ and $\pbraid_{n-1}$ are related via the Birman exact seqeunce  (Definition~\ref{def:birman-exact-sequence}), one might hope to get a similar relationship for Hurwitz stabilizers. Below, we 
show that the map $r_n \colon \pbraid_n \to \pbraid_{n-1}$
which forgets the $n$th strand is compatible with 
the stabilizer in certain cases. In order to make this precise, we will need
some notation.

\begin{figure}
    \centering
    \begin{tikzpicture}
        \newcommand{\x}{2}
        \node (a) at (0,0) {$G'$};
        \node (b1) at (-\x,\x) {$\mathbb{F}_{n-1}$};
        \node (b2) at (\x,\x) {$\mathbb{F}_{n-1}$};
        \node (c) at (0,2*\x) {$G$};
        \node (d1) at (-\x,3*\x) {$\mathbb{F}_{n}$};
        \node (d2) at (\x,3*\x) {$\mathbb{F}_{n}$};

        \draw[->] (d1) --node[above]{$\phi_\beta$} (d2);
        \draw[->] (b1) --node[above right, xshift=0.5cm]{$\phi_{\beta'}$} (b2);
        \draw[->] (d1) --node[left]{$p_n$} (b1);
        \draw[->] (d2) --node[right]{$p_n$} (b2);
        \draw[->] (d1) --node[below left]{$q$} (c);
        \draw[->] (d2) --node[below right]{$q$} (c);
        \draw[->] (b1) --node[below left]{$q'$} (a);
        \draw[->] (b2) --node[below right]{$q'$} (a);
        \draw[->] (c) --node[above left, yshift=0.5cm]{$f_n$} (a);
    \end{tikzpicture}
    \caption{A diagram of group automorphisms defined in 
    Remark~\ref{rem:forgetful-notation}. Viewed as a triangular
    prism, the three rectangular sides are always commutative
    (as described in the proof of 
    Proposition~\ref{prop:forgetting-a-strand-stabilizer}),
    but the top and bottom triangles are commutative if and only if
    $\beta$ and $\beta'$ are in the appropriate Hurwitz stabilizers,
    respectively.}
    \label{fig:forgetful-diagram}
\end{figure}
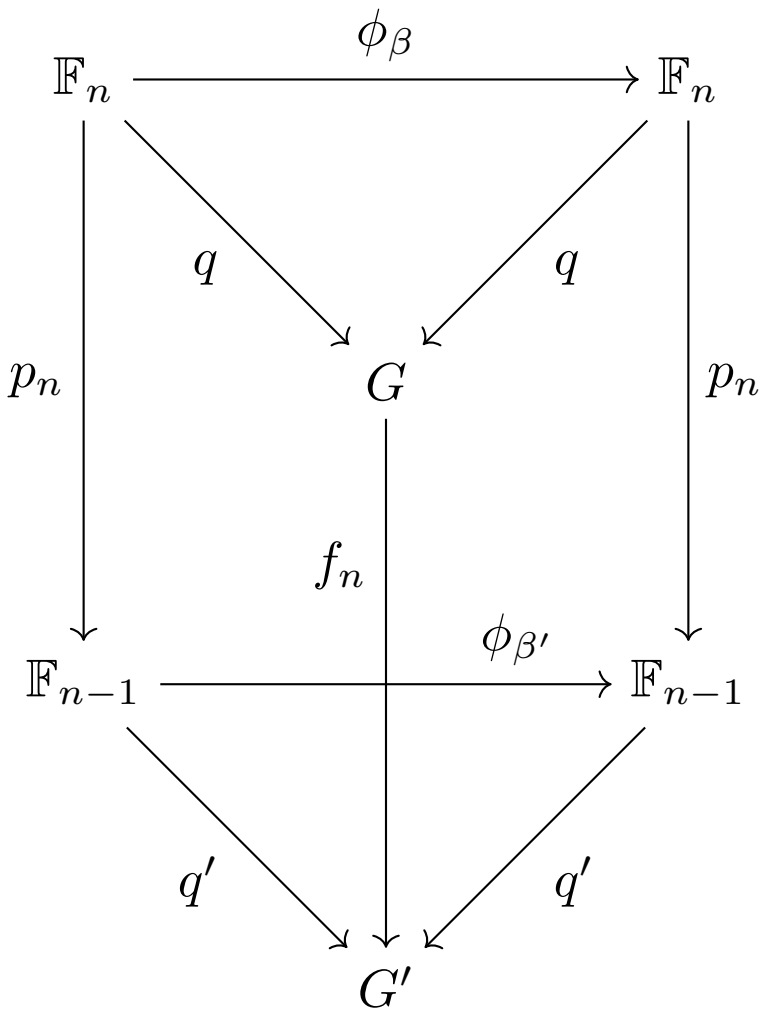

\begin{rem}
    \label{rem:forgetful-notation}
    Let $(G,\bs)$ be a marked group with $\bs = (s_1,\ldots,s_n)$,
    let $(G',\bs')$ be the marked subgroup $G' = \langle s_1,\ldots,s_{n-1}\rangle$
    with $\bs' = (s_1,\ldots,s_{n-1})$, and suppose that $G/N \cong G'$,
    where $N = \langle \langle s_n \rangle \rangle$ is the normal closure of
    $s_n$ in $G$. Then the quotient map $f_n \colon G \to G'$ can be viewed
    as forgetting $s_n$. Furthermore, define the free group
    $\mathbb{F}_n = \langle x_1,\ldots,x_n \rangle$
    and let $q \colon \mathbb{F}_n \to G$ be the quotient map 
    with $q(x_i) = s_i$ for all $i$. Similarly, let 
    $q' \colon \mathbb{F}_{n-1} \to G'$ be the restriction of $q$ to the 
    subgroup generated by $x_1,\ldots,x_{n-1}$. 
    Let $p_n \colon \mathbb{F}_n \to \mathbb{F}_{n-1}$ be the map which
    forgets the generator $x_n$. Finally,
    recall from the introduction that each $\beta \in \pbraid_n$ 
    determines an automorphism
    $\phi_\beta \colon \mathbb{F}_n \to \mathbb{F}_n$ via the Artin action,
    and if $\beta' = r_n(\beta)$ (where $r_n$ is the map forgetting the 
    $n$th strand from Definition~\ref{def:birman-exact-sequence}), then
    we also get an automorphism
    $\phi_{\beta'} \colon \mathbb{F}_{n-1} \to \mathbb{F}_{n-1}$.
    All of these fit into a (not necessarily commutative) diagram
    as illustrated in Figure~\ref{fig:forgetful-diagram}.
\end{rem}

For example, suppose $W_\Gamma$ is an even Coxeter group with 
ordered generating set $\bs = (s_1,\ldots,s_n)$, let $\Gamma'$
be the graph obtained from $\Gamma$ by removing the $n$th vertex,
and let $N = \langle \langle s_n \rangle \rangle$. Then
$W_\Gamma / N = W_{\Gamma'}$ and the content of 
Remark~\ref{rem:forgetful-notation} applies in this context.

\begin{prop}
    \label{prop:forgetting-a-strand-stabilizer}
    Let $r_n \colon \pbraid_n \to \pbraid_{n-1}$ be the map which 
    forgets the $n$th strand, and let $(G,\bs)$ be a marked group
    with $G/N \cong G'$ as in Remark~\ref{rem:forgetful-notation}.
    Then $r_n$ restricts to a surjection
    $r_n \colon\Stab_{\Hur}(G,\bs) \to \Stab_{\Hur}(G',\bs')$.
\end{prop}

\begin{proof}
    The primary obstacle is showing that the restriction of $r_n$ 
    is well-defined. Once this is complete, it is easy to see that 
    for any $\beta' \in \Stab_{\Hur}(G',\bs')$, there is a 
    $\beta \in \Stab_{\Hur}(G,\bs)$ with $r_n(\beta) = \beta'$ 
    obtained by adding a fixed $n$th strand, meaning that the 
    restricted map is surjective. To show that $r_n$ is well-defined,
    fix $\beta \in \pbraid_n$ and let $\beta' = r_n(\beta)$;
    we want to show that if $\beta \in \Stab_{\Hur}(G,\bs)$,
    then $\beta' \in \Stab_{\Hur}(G',\bs')$.

    Using the notation established in Remark~\ref{rem:forgetful-notation}, 
    we see that $\beta \in \Stab_{\Hur}(G,\bs)$ if and only if
    $q \circ \phi_\beta = q$. Similarly, $\beta' \in \Stab_{\Hur}(G',\bs')$ 
    if and only if $q' \circ \phi_{\beta'} = q'$. Thus, we 
    want to show that if $q \circ \phi_\beta = q$, then 
    $q' \circ \phi_{\beta'} = q'$. In order to do this, we will need
    two facts.
    
    First, we need to show that
    $p_n \circ \phi_\beta = \phi_{\beta'} \circ p_n$.
    The Birman exact sequence tells us that $\pbraid_n$
    splits as a semidirect product, allowing us to uniquely express
    $\beta = \gamma \beta'$, where $\gamma$ is a point-pushing braid
    in $\langle T_{1n}, T_{2n},\ldots, T_{n-1,n} \rangle$.
    As mentioned above, we can view $\beta'$ as an element of $\braid_n$
    instead of $\braid_{n-1}$ by adding in an $n$th strand which
    remains fixed. Since the
    Artin action of the braid group on $\mathbb{F}_n$ is a right action,
    we have $x_i \star \beta = (x_i \star \gamma) \star \beta'$
    and therefore $\phi_\beta = \phi_{\beta'}\circ \phi_\gamma$.
    Noting that $p_n$ commutes with $\phi_{\beta'}$ and 
    $p_n \circ \phi_\gamma = p_n$, we have
    \[
        p_n \circ \phi_\beta = p_n \circ \phi_{\beta'} \circ \phi_\gamma 
        = \phi_{\beta'} \circ p_n \circ \phi_\beta = \phi_{\beta'} \circ p_n
    \]
    as desired.

    It is much easier to see that $f_n \circ q = q' \circ p_n$,
    as this follows immediately from the definitions. Finally, 
    suppose that $q \circ \phi_\beta = q$. Then we have the following
    sequence of deductions:
    \begin{align*}
        q \circ \phi_\beta = q &&\Longrightarrow 
        && f_n \circ q \circ \phi_\beta = f_n \circ q \\
        && \Longrightarrow && q' \circ p_n \circ \phi_\beta = q' \circ p_n \\
        && \Longrightarrow && q' \circ \phi_{\beta'} \circ p_n = q' \circ p_n
    \end{align*}
    and since $p_n$ restricts to the identity on $\mathbb{F}_{n-1}$, we may
    conclude that $q' \circ \phi_{\beta'} = q'$. Therefore, the restricted map
    $r_n \colon \Stab_{\Hur}(G,\bs) \to \Stab_{\Hur}(G',\bs')$ is a well-defined
    surjective homomorphism and the proof is complete.
\end{proof}


\section{Action on reflecting hyperplanes} \label{sec:geometry}

In this section, we will specialize to consider the Hurwitz action on right-angled Coxeter groups, in order to use the geometry of these groups. Any Coxeter group acts by reflections on the Davis complex. In the right-angled case, this complex can be realized as a CAT(0) cube complex, allowing us to use the cubical structure to describe the reflections.  This geometry allows us to make concrete illustrations of some of the abstract concepts discussed in the previous sections. In \Cref{sec:DualArtin}, we discuss the implications of the study of Hurwitz stabilizers for questions about Coxeter groups and Artin groups. 

Given a right-angled Coxeter group $W_\Gamma$, we define the \textit{Davis complex}, $\Sigma_\Gamma$, as the flag cubical complex whose 1-skeleton is the Cayley graph of $W_\Gamma$. In \cite{Davis2008}, Davis constructs the Davis complex for an arbitrary Coxeter group as the geometric realization of a set of cosets of finite type parabolic subgroups. Davis' original construction is a barycentric subdivision of the flag complex on the Cayley graph for right-angled Coxeter groups, so we will use the simpler Cayley graph construction. The resulting space $\Sigma_\Gamma$ is a simply connected CAT(0) cube complex \cite{Davis2008, Dani2020}. The vertices of this complex are labeled by the group elements and each edge is associated with a generator of the group. The group $W_\Gamma$ acts on $\Sigma_\Gamma$ via the action by isometries on the Cayley graph. 
As $\Sigma_\Gamma$ is a CAT(0) cube complex, it comes equipped with a hyperplane structure. We can use these hyperplanes to study the Hurwitz action.

\begin{figure} 
    \centering
    \includegraphics[width=0.95\linewidth]{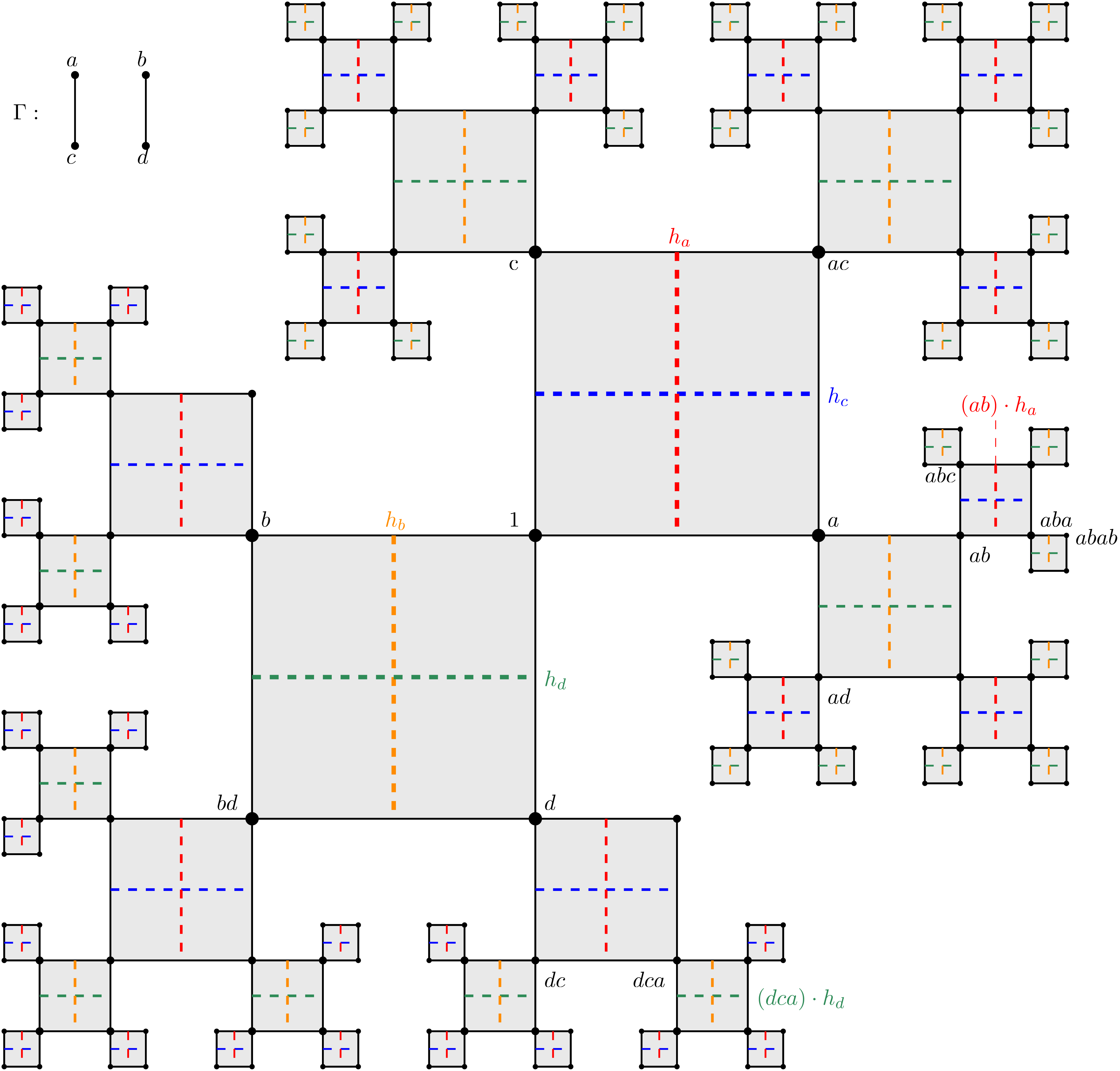}
    \caption{The cube complex $\Sigma_\Gamma$ for the right-angled Coxeter group $\langle a,b,c,d \ | \ ac=ca, bd=db \rangle$.}
    \label{fig:Hyperplane_Examples}
\end{figure}

\begin{figure}
    \centering
    \includegraphics[width=\linewidth]{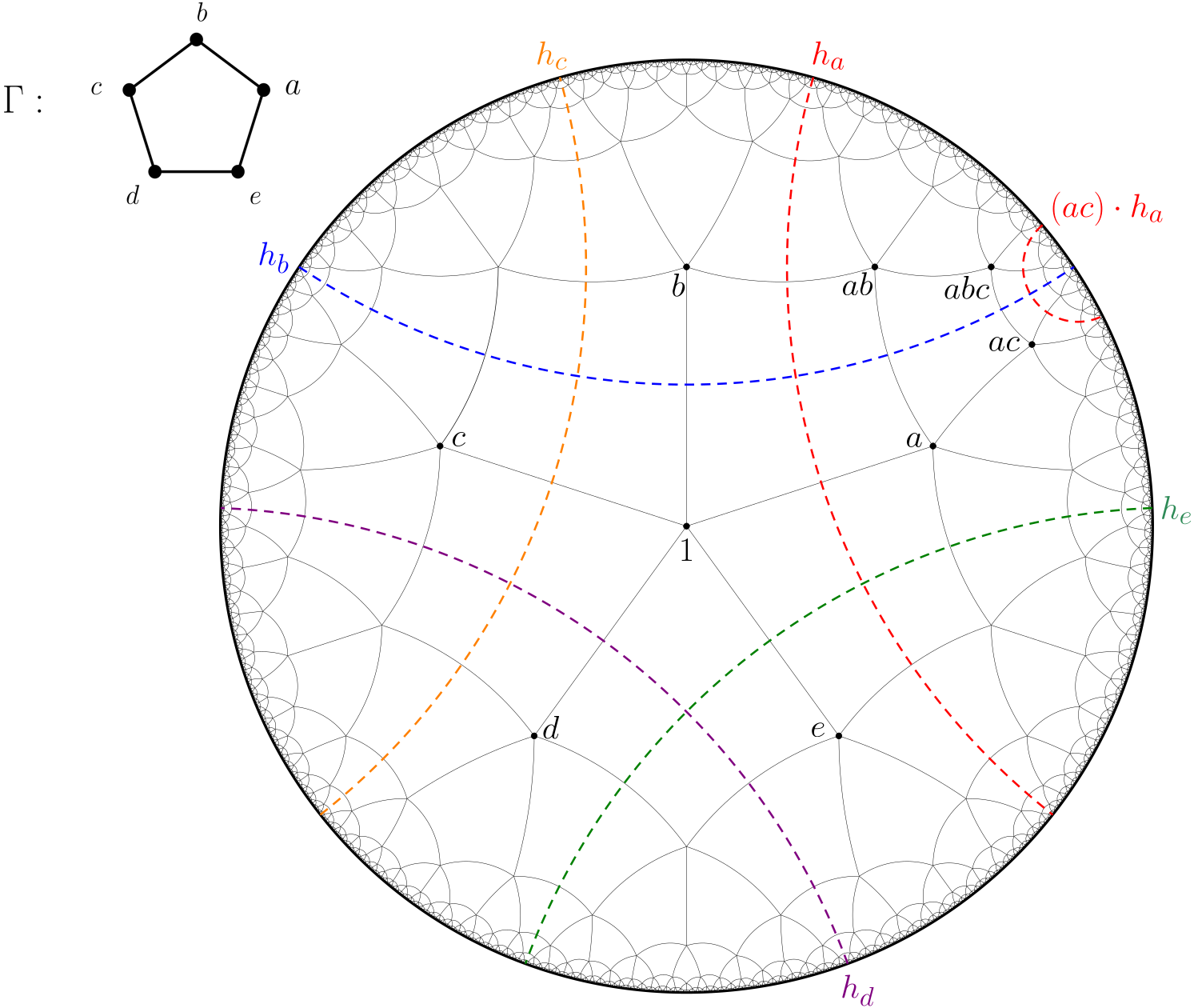}
    \caption{The cube complex $\Sigma_\Gamma$ for the pentagon right-angled Coxeter group. The metric on $\Sigma_\Gamma$ can be altered slightly so that the space can be embedded in $\mathbb{H}^2$.}
    \label{fig: pentatgon_hyperplanes}
\end{figure}

First we review the hyperplane structure of a CAT(0) cube complex and associate to each conjugate of a standard generator a hyperplane in $\Sigma_\Gamma$. 
In any CAT(0) cube complex, the midpoint of any edge in the complex is contained within a hyperplane that divides $\Sigma_\Gamma$ into two half spaces (for more background on CAT(0) cube complexes we refer the reader to \cite{HaglundWise2007,Genevois2020}). In our case, we associate the hyperplane passing through the edge between $g$ and $gs$ with the conjugate $gsg^{-1}$, because under the action on the Cayley graph, $gsg^{-1}$ exchanges the vertices $g$ and $gs$. In fact the action of $gsg^{-1}$ interchanges the two half-spaces on either side of this hyperplane, acting as a reflection on this space. We therefore denote this hyperplane by $h_{gsg^{-1}}$. In our earlier notation we were using $s^g$ to denote $Gsg$, where $G=g^{-1}$, so to agree with this notation we will denote $h_{gsG}$ by $h_s^G$. We say this hyperplane is \textit{of type s}, because all the edges it passes through are edges in the Cayley graph labeled by the generator $s$. (See Figures \ref{fig:Hyperplane_Examples} and \ref{fig: pentatgon_hyperplanes} for some examples of the space $\Sigma_\Gamma$ and some labeled hyperplanes.) 

When  $W_\Gamma$ acts on $\Sigma_\Gamma$ via the action on the Cayley graph, the action by $gsg^{-1}$ corresponds to a reflection about the hyperplane $h_s^G$. This gives a one-to-one correspondence between conjugates of the standard generators and reflections about hyperplanes in $\Sigma_\Gamma$. If we denote the set of all hyperplanes of type $s_i$ by $\mathcal{H}_i$, we can thus associate an element $\bc=(t_1,\dots, t_n) \in \red_T(c)$ with an $n$-tuple of hyperplanes $(h_1,\dots ,h_n)\in \mathcal{H}_1\times \dots \times \mathcal{H}_n$. Thus we can extend the Hurwitz action of a given braid $\sigma\in \pbraid_n$ on $\red_T(c)$ to a map on $\mathcal{H}_1\times \dots \times \mathcal{H}_n$. We denote this map by $(h_1,\dots , h_n)\mapsto( \tau_\sigma(h_1),\dots ,\tau_\sigma(h_n))$ omitting the $\sigma$ subscript when it is clear from context. 
Note that for a given $(h_1,\dots, h_n)$ and a given $\sigma$, mapping $h_i$ to $\tau_\sigma(h_i)$ corresponds to mapping $t_i$ to some conjugate $t_i^{g_i}$, and mapping $h_i$ to $h_i^{G_i}$ corresponds to the action of $G_i$ on the Cayley graph. Thus $\tau_\sigma(h_i)$ can be thought of as the image of $h_i$ under an isometry. The braid $\sigma$ will be in $\Stab_{\Hur}(W_\Gamma,\bc)$ if and only if these isometries fix $h_i$ for all $i$. 

Note that the isometry sending $h_i$ to $\tau_\sigma(h_i)$ is heavily dependent on $h_i$ and we cannot think of $\tau_\sigma$ as an isometry on its own. Similarly, we do not get an isometric action by $\pbraid_n$ on the space $\Sigma_\Gamma$. Each element of $\pbraid_n$ and each element of $\red_T(c)$ determines an $n$-tuple of isometries on $\Sigma_\Gamma$, but these isometries will depend heavily on the chosen Coxeter element and the order of the generators. 

\begin{figure} 
    \centering
    \includegraphics[width=\linewidth]{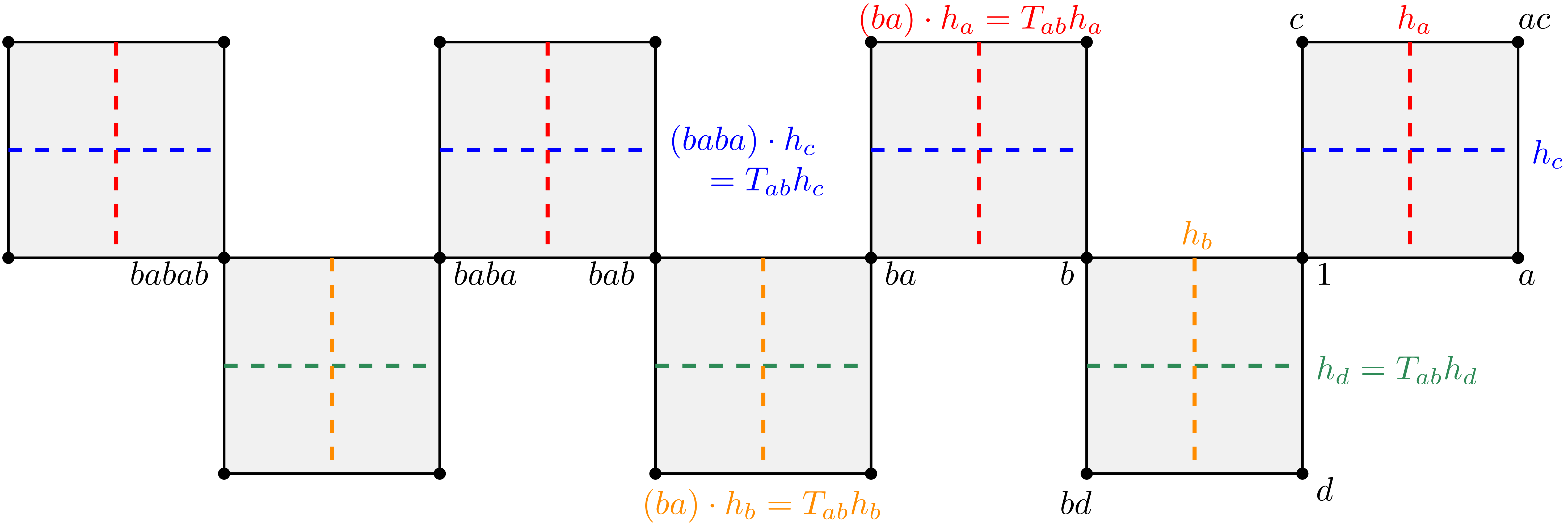}
    \caption{Here we apply the Hurwitz action of $T_{13}$ to the tuple $\bs=(a, c, b, d)$ and see how it transforms the 4 hyperplanes adjacent to the identity. The action on these 4 hyperplanes is highly dependent on the order in our chosen Coxeter element.}
    \label{fig: hyperplane twist example}
\end{figure}

 \begin{example} \label{ex:cube_complexes}
     Consider the Coxeter groups $\Gamma_1$ and $\Gamma_2$ from \Cref{fig:four-graphs}. These groups are isomorphic with four generators $a,b,c$ and $d$ and relations $ac=ca$ and $bd=db$. In both cases, the space $\Sigma_\Gamma$ is a infinite tree of squares as in the example in Figure $\ref{fig:Hyperplane_Examples}$. In the case of $\Gamma_2$, we can associate $s_1$ to $a$, $s_2$ to $b$, $s_3$ to $c$ and $s_4$ to d. If we apply the non-commuting twist $T_{12}=T_{ab}$ to the ordered 4-tuple of hyperplanes $(h_a,h_b,h_c,h_d)$, to get $(h_a^{BA}, h_b^{BA}, h_c, h_d)$ (See \Cref{prop:twist-formula}). Geometrically we get a translation of $h_a$ and $h_b$, but $h_c$ and $h_d$ are fixed. 

     In the case of $\Gamma_1$, we can associate $s_1$ to $a$, $s_2$ to $c$, $s_3$ to $b$ and $s_4$ to d. If we again apply a non-commuting twist $T_{13}=T_{ab}$ to the the ordered 4-tuple of hyperplanes $(h_a,h_c,h_b,h_d)$, we get $(h_a^{BA},h_c^{BABA} ,h_b^{BA}, h_d)$. Geometrically, we still get a translation of $h_a$ and $h_b$. However, because the order of the hyperplanes has changed, the result also translates $h_c$, as shown in \Cref{fig: hyperplane twist example}.

     In general the Davis Complex $\Sigma_\Gamma$ depends only on the isomorphism class of the Coxeter group, but the particular order of the hyperplanes determined by the order of the generators may affect the motion by a particular element of $\pbraid_n$.
  \end{example}

Let's generalize this example to see how the Hurwitz action of a single arbitrary twist transforms a given ($h_1,\dots, h_n) \in \mathcal{H}_1\times \dots \times \mathcal{H}_n$.  Recall that for any CAT(0) cube complex, the hyperplanes are convex subsets, so there is a well-defined distance that measures the length of a minimal length geodesic between any two hyperplanes. This minimal length geodesic may not be unique, but the distance is well-defined. We also know that any isometry of a CAT(0) cube complex is either elliptic, meaning it has at least one fixed point, or loxodromic, meaning it acts by translation along an axis.  We would like to describe the isometries $h_i\xmapsto{\phi_i}\tau(h_i)$ for each twist $T_{ij}$. 

\begin{thm}[Theorem~\ref{mainthm:twist-action-hyperplanes}]
\label{lem:twists acting on hyperplanes}
Consider an element $(h_1, \cdots ,h_n)\in \mathcal{H}_1\times \dots \times \mathcal{H}_n$ and a twist $T_{ij}$. The Hurwitz action of $T_{ij}$ corresponds to the following maps sending each $h_k\xmapsto{\phi_k} \tau(h_k)$. 
\begin{enumerate}
    \item If $h_i$ and $h_j$ intersect, then $\tau(h_k)=h_k$ for all $k\in \{1,\dots n\}$. 
    \item If $h_i$ and $h_j$ are parallel, let $\ell$ be a bi-infinite geodesic realizing the distance $d$ between $h_i$ and $h_j$.  Then up to a change of basepoint in the Cayley graph,

    \begin{itemize}
        \item $\tau(h_k)=h_k$ if  $k=i,j$.
        \item $\phi_k$ acts loxodromically with axis $\ell$ in the direction from $h_j$ towards $h_i$, translating by $2d$ if $k<i$ or $k>j$

        \item $\phi_k$ acts loxodromically with axis $\ell$ in the direction from $h_i$ towards $h_j$, translating by $2d$ if $i<k<j$
    \end{itemize}     

\end{enumerate}
\end{thm}

\begin{rem}
We are interested in $\Stab_{\Hur}(W_\Gamma,\bc)$ up to conjugation.  That is, 
$\sigma\in\Stab_{\Hur}(W_\Gamma,\bc)$ if and only if $\sigma^\beta\in \Stab_{\Hur}(W_\Gamma,\bc)^\beta$. Conjugating hyperplanes by $\beta$ corresponds to a translation of $\Sigma_\Gamma$ or to a different choice of basepoint in the Cayley graph. Thus we are most interested in how the maps $h_i\mapsto \tau(h_i)$ move the hyperplanes relative to eachother. In the case where $h_i$ and $h_j$ are parallel, the isometries moving each hyperplane $h_k$ will depend heavily on $k$ and thus in many examples will change the relative distance between $h_i$ and $h_k$ meaning that $T_{ij}$ will not be in the stabilizer of this factorization of the Coxeter element, even up to conjugation.
\end{rem}

\begin{proof}
This proposition follows directly from \Cref{prop:twist-formula}. We know that each hyperplane $h_k$ corresponds to some conjugate of $s_k$ denoted by $t_k$. According to our twist formula we see that

$$ T_{ij} \cdot (t_1,\ \dots \ t_n)=(t_1, \dots ,t_{i-1}, t_i^{t_it_j},  t_{i+1}^{t_it_jt_it_j}, \dots \ t_j^{t_it_j}, t_{j+1},  \dots, \ t_n)$$

Conjugating some $t_k$ by $t_i$ or $t_j$ sends the hyperplane $h_k$ to the reflection of $h_k$ about $h_i$ or $h_j$ respectively. Conjugating $t_k$ by $t_it_j$ corresponds to first reflecting $h_k$ about $h_j$ and then reflecting the resulting hyperplane about $h_i$. 

The rest of the lemma follows from the behavior of reflecting hyperplanes in CAT(0) cube complexes. Given two hyperplanes $h_i$ and $h_j$ in a CAT(0) cube complex intersecting in a point, reflecting first about $h_i$ and then about $h_j$ results in a rotation by $180^\circ$ about their point of intersection. Repeating this action twice (as instructed by the $t_it_jt_it_j$ for $t_k$ with $i<k<j$) results in a rotation by $360^\circ$. Both rotation by $180^\circ$ and rotation by $360^\circ$ preserve the hyperplanes as sets, so in this case all the hyperplanes will remain fixed.

In the case where the hyperplanes $h_i$ and $h_j$ are parallel, successive reflections first about $h_j$ and then about $h_i$ results in a loxodromic transformation along an axis transverse to both $h_i$ and $h_j$, translating by $2d$ in the direction from $h_j$ towards $h_i$, where $d$ is the distance between $h_i$ and $h_j$. In the case where $i<k<j$, our twist formula instructs us to repeat this loxodromic action twice and we get a translation of $h_k$ by $4d$. Thus according the twist formula from \Cref{prop:twist-formula}, we see that if $h_i$ and $h_j$ are parallel, then the Hurwitz action of $T_{ij}$ corresponds to fixing $h_k$ for $k<i$ or $k>j$, translating $h_i$ and $h_j$ by $2d$, and translating $h_k$ by $4d$ for $i<k<j$. Because we are interested in the relative distances of the hyperplanes, we simply observe that, up to a change is basepoint, this motion is the same as holding $h_i$ and $h_j$ fixed, translating $h_k$ by $2d$ for $i<k<j$ and translating by $-2d$ for $k<i$ or $k>j$. 
\end{proof}

This geometric way of thinking about the Hurwitz action gives us an intuitive explanation of how \Cref{ex:forbidden-commutator,ex:forbidden-conjugate} give us compositions of commuting and non-commuting twists that are nevertheless in the stabilizer of the Hurwitz action. 

\begin{figure}
    \centering
    \includegraphics[width=0.75\linewidth]{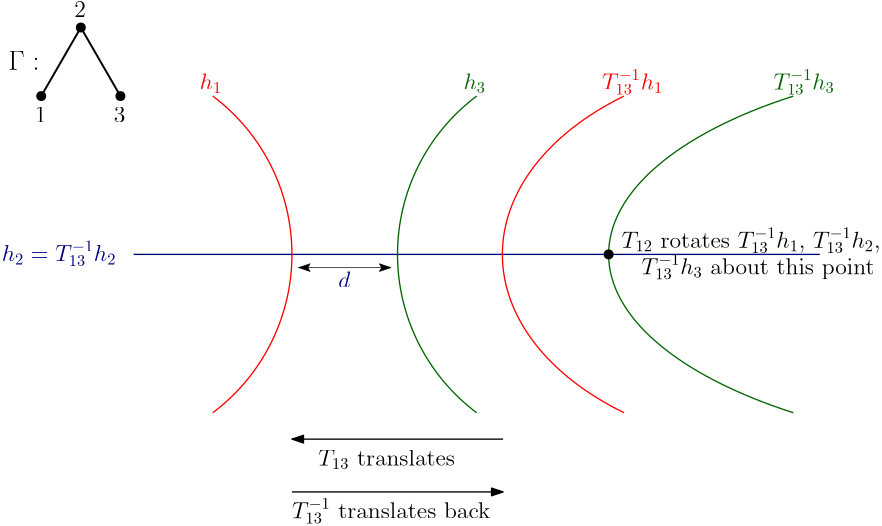}
    \caption{In this example we see that $\sigma=T_{13}T_{12}T_{13}^{-1}$ is in $\Stab_H(W_\Gamma,\bs)$, despite being a word containing the non-commuting twist $T_{13}$. Geometrically, $T_{13}$ is translating along the axis $h_2$ and hence stablizing $h_2$.}
    \label{fig:forbidden-conjugator}
\end{figure}

\textbf{Return to \Cref{ex:forbidden-conjugate}:} Suppose that $W_\Gamma$ is a right angled Coxeter group such that $m_{12}=m_{23}=2$ and $m_{13}=\infty$ and choose $\bs=(s_1,s_2,s_3,\dots s_n)$. We saw in \Cref{ex:forbidden-conjugate}, that $\sigma=T_{13}T_{12}T_{13}^{-1}$ 
can be written as a product of $T_{12}$ and $T_{23}$ and therefore must be in $\Stab_H(W_\Gamma,\bs)$. If we start with the $n$-tuple of hyperplanes surrounding the identity vertex $(h_1, \dots, h_n)$, we see that $h_1$ and $h_2$ intersect, $h_2$ and $h_3$ intersect, but $h_1$ and $h_3$ are parallel. Because hyperplanes are convex, the loxodromic axis mutually perpendicular to $h_1$ and $h_3$ is contained in $h_2$. If we apply the twists in $\sigma$ successively, we see that first $T_{13}^{-1}$ translates $h_1$ and $h_3$ along $h_2$ by $2d$ and translates $h_2$ along $h_2$ by $4d$ stabilizing $h_2$ as a set. The translated hyperplanes $T_{13}^{-1}h_1$ and $h_2$ intersect, so applying $T_{12}$ stabilizes all of the hyperplanes. Then finally $T_{13}$ acts loxodromically along $h_2$ translating any hyperplanes that moved back to their original location. Thus we can see that $\sigma$ stabilizes the hyperplanes around the identity and is in $\Stab_H(W_\Gamma,\bs)$. (See \Cref{fig:forbidden-conjugator})

\begin{figure}
    \centering
    \includegraphics[width=.95\linewidth]{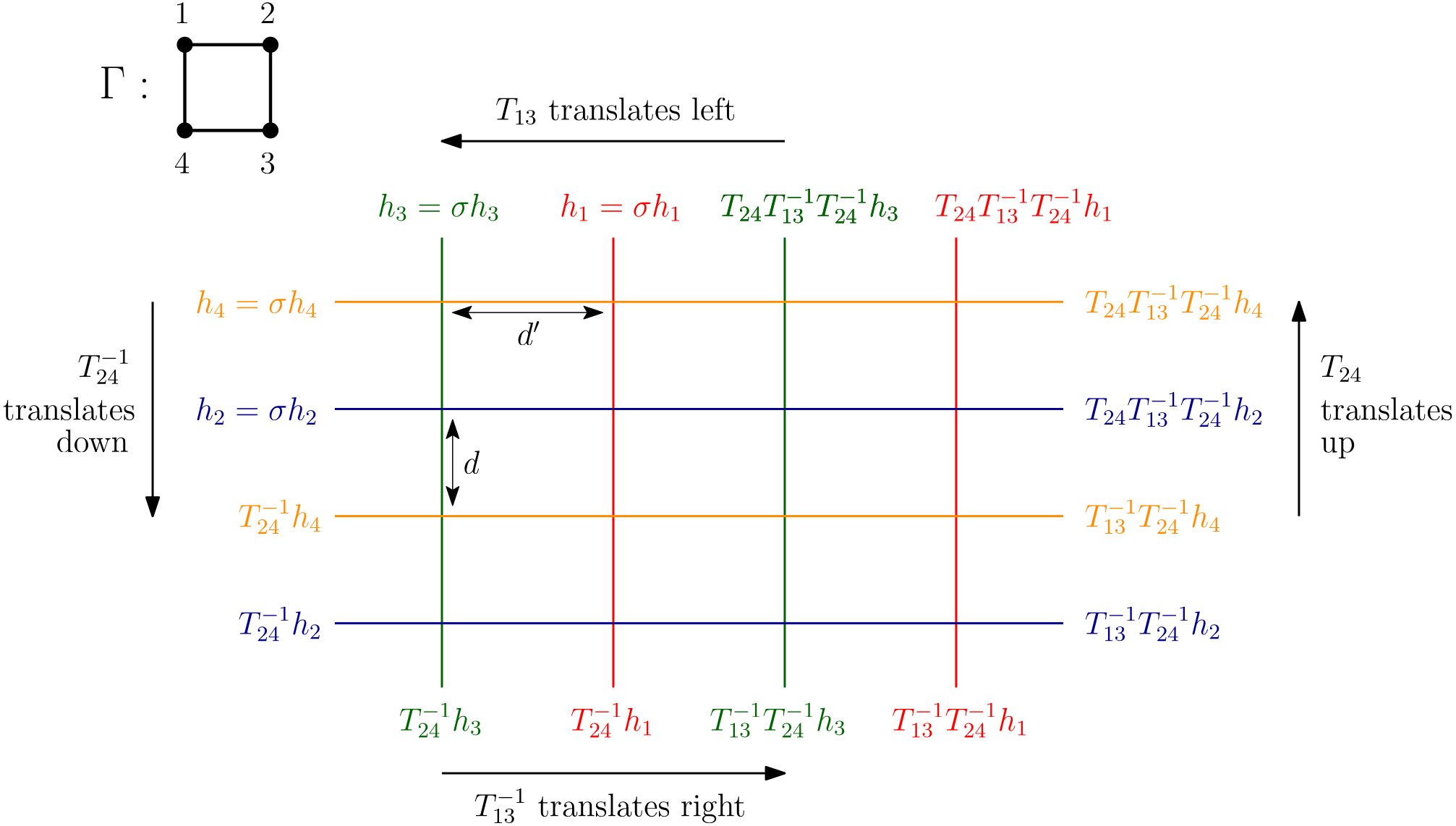}
    \caption{In this example, we see that $\sigma=[T_{13},T_{24}]$ is in $\Stab_H(W_\Gamma,\bs)$, despite being a word of non-commuting twists. Geometrically, $\sigma$ is moving the hyperplanes in a rectangle, first translating along $h_1$, then along $h_2$ the back along $h_1$ and then back along $h_2$. }
    \label{fig:forbidden-commutator}
\end{figure}

\textbf{Return to \Cref{ex:forbidden-commutator}:} Suppose that $W_\Gamma$ is a right-angled Coxeter group with $m_{12}=m_{23}=m_{34}=m_{14}=2$ and $m_{13}=m_{24}=\infty$ with $\bs=(s_1, s_2, s_3, s_4)$. In \Cref{ex:forbidden-commutator} we saw that the commutator $\sigma=[T_{13},T_{24}]$ is in $\Stab_H(W_\Gamma,\bs)$, despite being a word made entirely of non-commuting twists, as $\sigma$ can be rewritten using commuting twists. Hyperplane geometry gives us a more intuitive understanding of how $\sigma$ might appear in $\Stab_H(W_\Gamma,\bs)$. In any right-angled Coxeter group with these relations, if we look at the the four hyperplanes surrounding the identity vertex, we will see that $h_1,h_2,h_3$ and $h_4$ must form a rectangle. The hyperplanes $h_1$ and $h_3$ must be parallel to each other and transverse to $h_2$ and $h_4$. A loxodromic axis for $T_{13}$ must be contained in $h_2$ and $h_4$ as both contain geodesic segments from $h_1$ to $h_3$. The twists $T_{13}$ and $T_{13}^{-1}$ will translate along these axes in opposite directions. A similar pattern will hold for $T_{24}$ and $T_{24}^{-1}$. When we perform these twists in succession in $[T_{13},T_{24}]$, we see the 4 hyperplanes moving in a rectangle, returning to their original locations after all four twists (see \Cref{fig:forbidden-commutator}).

\section{Dual Artin groups} \label{sec:DualArtin}

In this section we recall the definition of dual Artin groups and 
provide some background on what is known to date. Since the basic
definitions for Coxeter and Artin groups were provided in the
introduction, we start by defining the absolute order for Coxeter groups.

\begin{defn}
    \label{def:abs-refl-length}
    Let $S$ be the standard generating set for $W_\Gamma$ and let 
    $T$ be the set of all conjugates of elements of $S$. Since each
    element of $T$ is an involution, every element of $W_\Gamma$ can 
    be represented by an element of the positive monoid generated by
    $T$, denoted $T^*$; for each $g\in W_\Gamma$, let $\ell_T(g)$
    be the minimum length among words in $T^*$ representing $g$.
    We say that $T$ is the set of \emph{reflections} for $W_\Gamma$ 
    and $\ell_T(g)$ is the \emph{absolute reflection length}. 
    This determines a natural partial order on $W_\Gamma$ (called the
    \emph{absolute order}) in which $h \leq g$ if and only if
    $\ell_T(g) = \ell_T(h) + \ell_T(h^{-1}g)$. Note that if 
    $[1,g]$ denotes the interval subposet consisting of all 
    $h \in W_\Gamma$ with $1 \leq h \leq g$, then $[1,g]$ may also
    be viewed as the poset whose order diagram is the union of
    all geodesics from $1$ to $g$ in the (right) Cayley graph of 
    $W_\Gamma$ with respect to $T$.
\end{defn}

We are now ready to define dual Artin groups.

\begin{defn}
    \label{def:dual-Artin-group}
    Fix a \emph{Coxeter element} $c \in W_\Gamma$ by taking
    the product of all elements in the standard generating set
    $S$ in any order and consider the interval $[1,c]$ in
    the absolute order on $W_\Gamma$. As we said above, $[1,c]$
    can be viewed as a subgraph of the Cayley graph for $W_\Gamma$ with
    respect to $T$, so each covering relation in the interval can be
    labeled by an element of $T$. If we let $T_0 \subseteq T$ be the 
    set of all elements of $W_\Gamma$ which appear as edge labels in
    $[1,c]$, then the \emph{dual Artin group} $A_{\Gamma,c}^*$ 
    is generated by $T_0$ with relations consisting of all words 
    obtained from closed loops in the order diagram of $[1,g]$ which
    are based at the minimum element.
\end{defn}

As mentioned in the introduction, each Artin group $A_\Gamma$ 
comes with a natural surjective homomorphism to its
dual counterpart $A_{\Gamma,c}^*$, and Conjecture~\ref{conj:dual-artin-isom}
asserts that this is an isomorphism. There are no known counterexamples to this conjecture, although a recent preprint underscored the
importance of $c$ being a Coxeter element in the construction of
$A_{\Gamma,c}^*$.
In \cite{baumeister26}, Baumeister, Paris, and Rees show
that if we replace $c$ with a \emph{proper quasi-Coxeter element},
then the resulting group is not isomorphic to the corresponding
Artin group (in type $D_n$ with $n \geq 5$).

One potential benefit of proving Conjecture~\ref{conj:dual-artin-isom} 
is that
if $[1,c]$ is a lattice (i.e. each pair of elements in the interval
has a unique meet and a unique join), then the dual Artin group
$A_{\Gamma,c}^*$ has a quasi-Garside structure, which provides
both a solution to the word problem and a classifying space with a finite
cell structure \cite{cmw04}. This lattice property
is known to hold in the following cases:
\begin{itemize}
	\item spherical Artin groups (\cite{bessis03}, \cite{brady-watt08});
	\item free groups (\cite{bessis06});
	\item $\widetilde{A}_n$ (\cite{digne06} for a certain choice of $c$);
	\item $\widetilde{C}_n$ (\cite{digne12});
	\item $\widetilde{G}_2$ (\cite{mccammond15});
	\item 3-generator Artin groups (\cite{delucchi24}).
\end{itemize}
Unfortunately, $[1,c]$ \emph{fails} to be a lattice in all other Euclidean types \cite{mccammond15}, although this deficiency can be overcome by injecting dual Euclidean Artin groups into certain ``crystallographic Garside groups'' \cite{mccammond17}.

Both of the preceding questions---whether $A_\Gamma \cong A_{\Gamma,c}^*$
and whether $[1,c]$ is a lattice---remain open for right-angled Artin 
groups. In fact, it is even unknown how to characterize the generating
set $T_0$ used in Definition~\ref{def:dual-Artin-group}. 

If $W_\Gamma$ is a Coxeter group with $T$ its set of reflections
(Definition~\ref{def:abs-refl-length}), and if $c$
is a Coxeter element for $W_\Gamma$, then $\br_n$ acts
by Hurwitz moves on $\red_T(c)$ since $T$ is closed under conjugation. 
As mentioned in the introduction, the Hurwitz action is known to be 
transitive on $\red_T(c)$ \cite{igusa-schiffler10,baumeister14}; 
in some cases, a stronger property holds.

\begin{defn}
    \label{def:local-hurwitz}
    Fix a Coxeter group $W_\Gamma$ with set of reflections $T$,
    as well as a Coxeter element $c$. If for all 
    $g$ in the interval $[1,c]$, the Hurwitz action 
    of $\br_{\ell(g)}$ on $\red_T(g)$ is transitive, we say
    that $W_\Gamma$ satisfies \emph{local Hurwitz transitivity}.
    (In \cite{resteghini24}, this is referred to as ``pan-transitivity.'')
\end{defn}

Two recent preprints (one by Wegener \cite{wegener26} and another
by Melliti \cite{melliti26}) announced proofs that local Hurwitz 
transitivity holds for all Coxeter groups.
Prior to that point, it was known to hold in the following cases:
\begin{itemize}
    \item finite Coxeter groups \cite{bessis03};
    \item affine Coxeter groups \cite{paolini21};
    \item rank-3 Coxeter groups \cite{delucchi24};
    \item crystallographic Coxeter groups \cite{hubery-krause}.
\end{itemize}
It is worth noting for our purposes that the final case above includes
right-angled Coxeter groups.

\begin{defn}
    \label{def:well-stabilized}
    Let $\bs= (s_1,\ldots,s_n)$ and $\bx = (x_1,\ldots,x_n)$ 
    be the standard ordered generating sets for 
    the Coxeter group $W_\Gamma$ and Artin group $A_\Gamma$ 
    respectively. Then the ordered pair 
    $(W_\Gamma,\bs)$ is \emph{well-stabilized} if the Hurwitz
    stabilizers $\Stab_{\Hur}(A_\Gamma,\bx)$ and 
    $\Stab_{\Hur}(W_\Gamma,\bs)$ are equal. Note that by
    Lemma~\ref{lem:art-subgroup-cox}, the existence of 
    a homomorphism $\phi \colon A_\Gamma \to W_\Gamma$ implies that
    $\Stab_{\Hur}(A_\Gamma,\bx) \leq \Stab_{\Hur}(W_\Gamma,\bs)$.
\end{defn}

Recent work of Resteghini \cite{resteghini24} showed that
if $(W_\Gamma,c)$ is well-stabilized and satisfies 
local Hurwitz transitivity, then the dual Artin group 
$A_{\Gamma,c}^*$ is isomorphic to $A_\Gamma$. 
Combined with the aforementioned work of Wegener and Melleti,
this gives the following theorem.

\begin{thm}[\cite{resteghini24,melliti26,wegener26}]
    \label{thm:well-stabilized-isom}
    If $(W_\Gamma,\bs)$ is well-stabilized, 
    then the dual Artin group $A_{\Gamma,c}^*$ is isomorphic
    to the standard Artin group $A_\Gamma$.
\end{thm}

Thus, as articulated in the introduction, the dual Artin isomorphism
conjecture reduces to understanding Hurwitz stabilizers for the action on
reflection factorizations of Coxeter elements.

\bibliographystyle{alpha}
\bibliography{twists.bib}

\end{document}